\documentclass[11pt,reqno]{amsproc}

\usepackage[T1]{fontenc}
\usepackage{amsmath,amsfonts,amssymb,amsthm}
\usepackage{mathrsfs}
\usepackage{graphicx}
\usepackage[usenames,dvipsnames]{color}
\usepackage{times}
\usepackage{bbm}
\usepackage[margin=1in]{geometry}
\usepackage{mathtools}
\usepackage{cite}
\usepackage[
  colorlinks=true,
  pdfstartview=FitV,
  linkcolor=BrickRed,
  citecolor=black,
  urlcolor=black
]{hyperref}

\numberwithin{equation}{section}
\allowdisplaybreaks[2]

\theoremstyle{plain}
\newtheorem{theorem}{Theorem}[section]
\newtheorem{proposition}[theorem]{Proposition}
\newtheorem{lemma}[theorem]{Lemma}

\theoremstyle{definition}

\theoremstyle{remark}
\newtheorem{remark}[theorem]{Remark}

\DeclareMathOperator{\diver}{div}

\newcommand{\rh}{\bar\rho}
\newcommand{\Om}{\Omega}
\newcommand{\dd}{\,\mathrm d}

\title[Stability of Rotating Couette Flow]
{Exponential stability of two-dimensional rotating Couette flow
 for the compressible Navier--Stokes equations}

\author[M. Li]{Mingjie Li}
\address{College of Science, Minzu University of China,
Beijing 100081, P. R. China}
\email{lmjmath@163.com}

\author[M. Zuo]{Meiqi Zuo}
\address{College of Science, Minzu University of China,
Beijing 100081, P. R. China}
\email{zmq13045303798@163.com}

\date{}

\begin{document}

\maketitle
\begin{abstract}
We prove linear and nonlinear exponential stability of two-dimensional rotating Couette flow for the barotropic compressible Navier--Stokes equations in a horizontally periodic channel with Dirichlet boundary conditions for the velocity. The pressure--Coriolis balance determines the background density, which is nonconstant when \(\beta\ne0\). The basic energy estimate yields stability when \(\mu>\mu_*(\beta)\), where \(\beta\) is the rotation parameter. For \(\beta<0\) or \(1<\beta<\beta_{\max}\),
a weighted energy identity 
cancels the shear--rotation cross terms of the
zero horizontal mode.
The remaining shear term is controlled by the
first nonzero horizontal Fourier mode, leading
to the improved condition \(\mu>\mu_1(\beta)\),
with \(0<\mu_1(\beta)<\mu_*(\beta)\). Under either viscosity condition, linear perturbations with zero total mass decay exponentially. Compensating estimates for the density, together with normal derivative estimates, close the nonlinear \(H^2\) energy estimate and yield a unique global strong solution and exponential convergence for sufficiently small \(H^2\) perturbations satisfying the boundary compatibility and equal-mass conditions.
\end{abstract}


\section{Introduction}\label{r:introduction}

Let \(\Omega=\mathbb T\times(-L,L)\), where \(\mathbb T=\mathbb R/(2\pi\mathbb Z)\). We consider the two-dimensional barotropic compressible Navier--Stokes equations with rotation:
\begin{equation}\label{e1}
\begin{cases}
\partial_t\rho+\operatorname{div}(\rho u)=0,\\
\partial_t(\rho u)+\operatorname{div}(\rho u\otimes u)
+\nabla P(\rho)+\beta\rho u^\perp
=\mu\Delta u+(\mu+\mu')\nabla\operatorname{div}u.
\end{cases}
\end{equation}
Here \(\rho=\rho(t,x,y)>0\) denotes the density, \(u=(u_1,u_2)(t,x,y)\) the velocity, and \(P(\rho)=\rho^\gamma\) the pressure, where \(\gamma>1\). The initial density and velocity are
\[
\rho(0,x,y)=\rho_{\rm in}(x,y),\qquad
u(0,x,y)=u_{\rm in}(x,y).
\]
We denote \(u^\perp=(-u_2,u_1)\). The parameter \(\beta\) is the signed Coriolis coefficient. The viscosity coefficients satisfy \(\mu>0\) and \(\mu+\mu'\ge0\). We impose periodicity in \(x\) and the Dirichlet boundary conditions
\[
u(t,x,\pm L)=(\pm L,0).
\]

The rotating Couette steady state is
\[
(\rho,u)=(\bar\rho(y),\bar u(y)),\qquad \bar u(y)=(y,0).
\]
The background density is determined by the pressure--rotation balance
\begin{equation}\label{e2}
\frac{\mathrm d}{\mathrm dy}P(\bar\rho)+\beta y\bar\rho=0.
\end{equation}
For a prescribed central density \(\bar\rho(0)>0\), this gives
\begin{equation}\label{e3}
\bar\rho(y)=\left(\bar\rho(0)^{\gamma-1}
-\frac{\gamma-1}{2\gamma}\beta y^2\right)^{1/(\gamma-1)}.
\end{equation}
Strict positivity on \([-L,L]\) holds precisely when
\begin{equation}\label{e4}
-\infty<\beta<\beta_{\max}
:=\frac{2\gamma\bar\rho(0)^{\gamma-1}}{(\gamma-1)L^2}.
\end{equation}
We study the linear and nonlinear exponential stability of this steady state under perturbations with the same total mass.

In compressible systems, density has no direct viscous dissipation. Its decay relies on the coupling between the continuity and momentum equations. For sufficiently small Reynolds and Mach numbers, Kagei\cite{Kagei2011} proved nonlinear asymptotic stability of constant-density plane Couette flow in an infinite layer, with a one-dimensional heat equation with convection describing the leading long-time behavior. For two-dimensional compressible parallel flow, Kagei\cite{Kagei2012} identified a one-dimensional viscous Burgers profile governing the leading behavior. Aoyama and Kagei\cite{AoyamaKagei2015} established asymptotic stability of compressible parallel flow in a cylindrical domain under small Reynolds and Mach number conditions, with a one-dimensional viscous Burgers equation governing the leading perturbation profile.

Enomoto and Kagei\cite{EnomotoKagei2017} studied the linearized semigroup around a spatially periodic steady state. For sufficiently small Reynolds and Mach numbers, they obtained lower-dimensional heat diffusion asymptotics with an exponentially decaying remainder. Li and Zhang\cite{LiZhang2017} studied three-dimensional compressible Couette flow with a Navier-slip condition at the lower boundary. They proved asymptotic stability under suitable relations among the slip length, Reynolds number, and Mach number, and showed that a suitable slip length relaxes the Reynolds number restriction. For global regular solutions of the full compressible system on
the three-dimensional torus, Zhang and Zi\cite{ZhangZi2020}
proved a remarkable result on exponential convergence to equilibrium
when density and temperature have positive lower bounds and
finite upper bounds uniform in time.

For compressible Taylor--Couette flow between concentric rotating cylinders, Kagei and Teramoto\cite{KageiTeramoto2020} analyzed the linearized spectrum, including the dependence of critical eigenvalues on the cylinder rotation rates and their incompressible limit as the Mach number tends to zero. Wang\cite{Wang2023TaylorCouette} proved global stability of compressible Taylor--Couette flow in a bounded annular domain for small perturbations and sufficiently small cylinder rotation speeds. Li and Wang\cite{LiWang2025TaylorCouette} studied its nonlinear stability.

Antonelli, Dolce, and Marcati\cite{ADM2021}
established inviscid damping of the solenoidal velocity
component and showed that, in the viscous case,
perturbations may undergo transient growth of order
\(\nu^{-1/6}\) on the time scale \(\nu^{-1/3}\),
followed by exponential decay, where $\nu$ denotes the viscosity
parameter in their analysis.
For three-dimensional isentropic compressible Couette
flow, Zeng, Zhang, and Zi\cite{ZZZ2022} proved
enhanced dissipation and identified a lift-up effect
in the streamwise velocity average. On \(\mathbb T\times\mathbb R\), Huang, Li, and Xu\cite{HuangLiXu2026} established nonlinear stability under a combined initial smallness condition of order \(\mu^\alpha\), where \(\alpha>11/3\) and \(\mu\) is proportional to \(\mathrm{Re}^{-1}\). Their initial assumptions include \(H^2\) control of the antiderivative variables associated with the zero modes, \(L^1\) control of the density and vertical momentum perturbations, and \(H^5\) control of the density and velocity perturbations, together with restrictions on the Mach number and viscosity coefficients. Li, Wang, and Zhang\cite{LiWangZhang} proved global existence and stability for \(H^4\) initial perturbations of size at most \(c\mathrm{Re}^{-1}\).

Chen and Ju\cite{ChenJu2025} considered a two-dimensional full compressible system in a horizontally periodic channel with no-slip and isothermal walls. They proved global existence and asymptotic stability for small initial perturbations when the Reynolds number, Mach number, and wall temperature difference are sufficiently small. They also obtained the low Mach number limit when the wall temperatures coincide.

The incompressible Couette results most relevant here concern modified energy functionals, Sobolev stability thresholds, damping, and enhanced dissipation. For incompressible Couette flow, we write
$\mathrm{Re}=\nu^{-1}$, where $\nu$ is the normalized
kinematic viscosity.

Kaiser, Tilgner, and von Wahl \cite{KaiserTilgnerVonWahl2005} constructed a generalized energy functional that improves the classical energy stability bound for incompressible plane Couette flow.

For nonrotating flows, Bedrossian, Masmoudi, and Vicol \cite{BMV2016} studied enhanced dissipation and inviscid damping near two-dimensional Couette flow in the inviscid limit. In three dimensions, Bedrossian, Germain, and Masmoudi \cite{BGM2017} established global stability for initial velocity perturbations satisfying\[
\|u_{\mathrm{in}}-\bar u\|_{H^s}
\le c\mathrm{Re}^{-3/2},
\qquad s>\frac92.\]
The solution remains within an \(O(\mathrm{Re}^{-1/2})\) neighborhood of Couette flow in \(L^2\) and approaches a streamwise-independent streak on the enhanced dissipation time scale. Bedrossian, Germain, and Masmoudi \cite{BGM2019}
surveyed the stability of Couette flow at high
Reynolds numbers in two and three dimensions.

In a two-dimensional finite channel with Dirichlet boundary conditions, Chen, Li, Wei, and Zhang \cite{CLWZ2020} established a quantitative stability threshold for \(H^2\) initial velocity perturbations of size at most \(c\mathrm{Re}^{-1/2}\), using resolvent estimates and space--time bounds. For inviscid monotone shear flows in a finite channel, Jia \cite{Jia2020} established linear inviscid damping. In three dimensions, Wei and Zhang \cite{WeiZhang2021} obtained global stability for \(H^2\) velocity perturbations of size at most \(c\mathrm{Re}^{-1}\) on \(\mathbb T\times\mathbb R\times\mathbb T\), controlling zero-mode growth and the rapid dissipation of nonzero modes. Chen, Wei, and Zhang \cite{ChenWeiZhang2023} established linear inviscid damping and enhanced dissipation for monotone shear flows. In a three-dimensional finite channel, Chen, Wei, and Zhang \cite{ChenWeiZhang2024} proved stability at the \(H^2\) perturbation scale \(c\mathrm{Re}^{-1}\) and rapid convergence to a streak for \(t\gg\mathrm{Re}^{1/3}\).

For a two-dimensional finite channel with Navier-slip boundary conditions, Wei and Zhang \cite{WeiZhang2026} obtained a quantitative asymptotic stability threshold for \(H^4\) velocity perturbations of size at most \(c\mathrm{Re}^{-1/3}\). The solution rapidly approaches a nearby shear flow for \(t\gg\mathrm{Re}^{1/3}\).

For rotating Couette flow, the stability results depend on the rotation regime. For \(\beta=1\), Huang, Sun, and Xu \cite{HuangSunXuRotation2024} quantified nonlinear stability by establishing a threshold of size \(c\mathrm{Re}^{-2}\) for \(H^s\) velocity perturbations, where \(s>9/2\). For \(|\beta|\ge2\), Huang, Sun, and Xu \cite{HuangSunXu2026} demonstrated the stabilizing effect of rotation through a Sobolev stability threshold of size \(c\mathrm{Re}^{-1}\) for \(H^s\) velocity perturbations, \(s>9/2\), using rotational dispersion to control zero-mode lift-up growth.
In the regimes \(\beta<0\) or \(\beta>1\), Coti Zelati, Del Zotto, and Widmayer \cite{CDW2025} combined shear mixing with inertial-wave dispersion. Under a vanishing double-mean condition and smallness in \(H^{N+2}\cap W^{6,1}\), \(N>3\), they obtained a perturbation scale \(c\mathrm{Re}^{-8/9}\), improved to \(c\mathrm{Re}^{-5/6}\) in a sufficiently fast rotation regime.

Our stability conditions follow from two energy estimates. Set
\[
n=\rho-\bar\rho,\qquad v=u-\bar u.
\]
The Coriolis force is skew-symmetric and contributes no term to the basic energy identity, whereas the background shear contributes$\displaystyle 
\int_\Omega\bar\rho v_1v_2.$
The optimal bound
\[
\left|\int_\Omega\bar\rho v_1v_2\right|
\le\mu_*(\beta)\|\nabla v\|_{L^2}^2
\]
yields stability when \(\mu>\mu_*(\beta)\), where \(\mu_*(\beta)\) is defined in \eqref{r:QE}. We further prove that, for fixed \(L\), \(\gamma\), and \(\bar\rho(0)\), this threshold is strictly decreasing and locally Lipschitz continuous in \(\beta\).

For \(\beta<0\) or \(1<\beta<\beta_{\max}\), we improve this condition by modifying the energy of the zero horizontal mode. Weighting its horizontal kinetic energy by
\(\beta/(\beta-1)>0\) cancels the shear--rotation
cross terms.
The remaining shear contribution involves only nonzero horizontal modes and satisfies
\[
\left|\int_\Omega\bar\rho v_{1,\ne}v_{2,\ne}\right|
\le\mu_1(\beta)\|\nabla v_{\ne}\|_{L^2}^2,
\]
where \(v_{\ne}\) denotes the nonzero horizontal Fourier modes and \(\mu_1(\beta)\) is defined in Proposition~\ref{r:nonzero-shear}. The first nonzero horizontal Fourier mode determines this optimal constant, and
\[
0<\mu_1(\beta)<\mu_*(\beta).
\]

\section{Stability results}\label{r:section-2}

We next derive the perturbation equations around this steady state. We denote the density and velocity perturbations by $n=\rho-\bar\rho$ and $v=u-\bar u=(v_1,v_2)$. We denote the enthalpy by $H$, where\[
\begin{aligned}
H(\rho)=\frac{\gamma}{\gamma-1}\rho^{\gamma-1}.\end{aligned}
\]We denote the initial perturbations by
\[
n_{\mathrm{in}}:=\rho_{\mathrm{in}}-\bar\rho,
\qquad
v_{\mathrm{in}}:=u_{\mathrm{in}}-\bar u,
\qquad
\int_\Omega n_{\mathrm{in}}\,dx\,dy=0.
\]
For \(\rho>0\), the velocity equation is
\[
\partial_t u+(u\cdot\nabla)u+\nabla H(\rho)+\beta u^\perp
=\rho^{-1}[\mu\Delta u+(\mu+\mu')\nabla\diver u].
\]
Linearizing around $(\bar\rho,\bar u)$ gives
\begin{equation}\label{e5}
\begin{cases}
\partial_t n+y\partial_x n+\diver(\rh v)=0,\\
\partial_t v_1+y\partial_x v_1+(1-\beta)v_2+\partial_x(H'(\rh)n)
=\rh^{-1}[\mu\Delta v_1+(\mu+\mu')\partial_x\diver v],\\
\partial_t v_2+y\partial_x v_2+\beta v_1+\partial_y(H'(\rh)n)
=\rh^{-1}[\mu\Delta v_2+(\mu+\mu')\partial_y\diver v].
\end{cases}
\end{equation}
The perturbations satisfy
\[
v(t,x,\pm L)=0,\qquad(n,v)(t,x+2\pi,y)=(n,v)(t,x,y).
\]
With $H'(\bar\rho)=\gamma\bar\rho^{\gamma-2}>0$, we denote the basic energy by\[
\begin{aligned}E(t):=\frac12\int_\Omega\bigl(H'(\bar\rho)n^2+\bar\rho|v|^2\bigr).\end{aligned}
\]
The basic energy estimate is governed by the following shear threshold. Here $H_0^1$ denotes the $H^1$ space of functions that are $2\pi$-periodic in $x$ and have zero trace at $y=\pm L$. We define the energy threshold by
\begin{equation}\label{r:QE}
\mu_{\ast}(\beta):=
\sup_{0\ne V\in H_0^1}
\displaystyle \frac{\int_\Omega \bar\rho  |V_1V_2|\,\mathrm dx\,\mathrm dy}
{\displaystyle\|\nabla V\|_{L^2}^2}.
\end{equation}
By the definition of $\mu_*(\beta)$, for every $V\in H_0^1(\Omega)$,\[
\begin{aligned}\left|\int_\Omega\bar\rho V_1V_2\right|\leq\mu_*(\beta)\|\nabla V\|_{L^2}^2.\end{aligned}
\]Consequently,\begin{equation}\label{r:signed-coercive}
\begin{aligned}
&\mu\|\nabla V\|_{L^2}^2+(\mu+\mu')\|\operatorname{div}V\|_{L^2}^2+\int_\Omega\bar\rho V_1V_2\\ &\geq(\mu-\mu_*(\beta))\|\nabla V\|_{L^2}^2+(\mu+\mu')\|\operatorname{div}V\|_{L^2}^2\\ &\geq(\mu-\mu_*(\beta))\|\nabla V\|_{L^2}^2.\end{aligned}
\end{equation}

\begin{proposition}\label{r:monotone-new}
Fix \(L,\gamma,\bar\rho(0)\). Then \(\mu_\ast(\beta)\) is strictly decreasing and locally Lipschitz continuous on \((-\infty,\beta_{\max})\).
\end{proposition}

We next introduce the optimal shear constant for
the nonzero horizontal modes.

\begin{proposition}\label{r:nonzero-shear}
We denote the optimal nonzero-mode shear constant by
\[
 \mu_1(\beta)=\frac12
 \sup_{0\ne\varphi\in H_0^1(-L,L)}
 \frac{\int_{-L}^L\bar\rho|\varphi|^2\,dy}
 {\int_{-L}^L(|\varphi'|^2+|\varphi|^2)\,dy}.
\]
For \(w\in H_0^1(\Omega)\) of zero horizontal mean,
\[
 \left|\int_\Omega\bar\rho w_1w_2\right|
 \le\mu_1(\beta)\|\nabla w\|_{L^2}^2.
\]
The constant is optimal. For every
\(\beta<\beta_{\max}\),
\(0<\mu_1(\beta)<\mu_*(\beta)\).
Moreover,
\[
\mu_1(\beta)
\le\frac{2L^2\displaystyle\max_{[-L,L]}\bar\rho}
{4L^2+\pi^2},
\]
with equality if and only if \(\beta=0\).
At fixed \(L,\gamma,\bar\rho(0)\),
\[
\lim_{\beta\to0^-}
\bigl(\mu_*(\beta)-\mu_1(\beta)\bigr)
=
\frac{8L^4\bar\rho(0)}
{\pi^2(\pi^2+4L^2)}.
\]
\end{proposition}

The nonlinear perturbation equations are
\begin{equation}\label{r:material}
\begin{cases}
\partial_tn+y\partial_xn+\operatorname{div}(\rh v)=F,\\
\partial_tv+y\partial_xv+((1-\beta)v_2,\beta v_1)+\nabla(H'(\rh)n)
\\\qquad =\rh^{-1}[\mu\Delta+(\mu+\mu')\nabla\operatorname{div}]v+G,
\end{cases}
\end{equation}where
\[
F=-\operatorname{div}(nv),\]and
\[
G=-v\cdot\nabla v-\nabla[H(\rho)-H(\rh)-H'(\rh)n]
+(\rho^{-1}-\rh^{-1})[\mu\Delta v+(\mu+\mu')\nabla\operatorname{div} v].
\]
Using \eqref{r:material}, periodicity, and the homogeneous Dirichlet condition, we obtain
\begin{equation}\label{r:mass}
\frac{d}{dt}\int_\Omega n\,dx\,dy=0,\qquad
\|v\|_{L^2}\le\sqrt{2}L\|\nabla v\|_{L^2}.
\end{equation}

We can now state the linear and nonlinear stability results.

\begin{theorem}[Linear exponential stability]\label{r:linear-stability}
Let \((n,v)\) be a smooth solution of \eqref{e5} satisfying the periodicity and Dirichlet boundary conditions above and
\[
\int_\Omega n(0,x,y)\,\mathrm dx\,\mathrm dy=0,
\qquad
\mu>\mu_*(\beta).
\]
Then
\begin{equation}\label{e9}
E(t)\le Ce^{-\alpha t}E(0),\qquad t\ge0.
\end{equation}
Here \(C\ge1\) and \(\alpha>0\) depend only on \(\beta,L,\gamma,\bar\rho(0),\mu,\mu'\) and are independent of time and the initial perturbation.
\end{theorem}

\begin{theorem}[Linear stability in specific rotation ranges]\label{r:split-linear-main} Assume
\begin{equation}\label{r:split-parameters}
\beta<\beta_{\max},\qquad
\beta(\beta-1)>0,\qquad
\mu+\mu'\ge0,\qquad
\mu>\mu_1(\beta).
\end{equation}
Then any smooth solution of \eqref{e5} satisfying the periodicity, Dirichlet boundary, and zero-total-mass conditions above obeys
\[
E(t)\le C e^{-\alpha t}E(0),\qquad t\ge0.
\]
Here \(C\ge1\) and \(\alpha>0\) depend only on \(\beta,L,\gamma,\bar\rho(0),\mu,\mu'\) and are independent of time and the initial perturbation.
\end{theorem}

\begin{theorem}[Global nonlinear exponential stability]\label{r:global}
Suppose \(\mu>\mu_{\ast}(\beta)\) and set \(\xi=\min\{1,\mu-\mu_{\ast}(\beta)\}\). There exist constants $C,C_{10}>0$ and $\alpha>0$,
depending only on the fixed parameters, such that initial data of perturbations satisfying
\[
n_{\rm in}\in H^2,\quad v_{\rm in}\in H^2\cap H_0^1,
\quad \int_\Om n_{\rm in}=0,\quad
\|(n_{\rm in},v_{\rm in})\|_{H^2}\le C_{10}^{-1}
\]
generate a unique global strong solution. For each finite \(T>0\),
\[
\begin{aligned}
&n,v\in C([0,T];H^2),\qquad \partial_tn\in C([0,T];H^1),\\
&v\in L^2(0,T;H^3),\qquad
\partial_tv\in C([0,T];L^2)\cap L^2(0,T;H_0^1).
\end{aligned}
\]
The solution satisfies \(\displaystyle \rho\ge\frac12\displaystyle \min_ {[-L,L]}\rh>0\) and
\[
\|(n,v)(t)\|_{H^2}^2\le C\xi^{-1}e^{-\alpha t}
\|(n_{\rm in},v_{\rm in})\|_{H^2}^2,\qquad
E(t)\le3e^{-\alpha t}E(0),\quad t\ge0,\]and\[
\int_0^\infty(\|n\|_{H^2}^2+\|v\|_{H^3}^2)\dd t
\le C\xi^{-1}\|(n_{\rm in},v_{\rm in})\|_{H^2}^2.
\]

\end{theorem}

\begin{theorem}[Global stability in specific rotation ranges]\label{r:split-main}
Assume \eqref{r:split-parameters}.
There exist \(C,C_{17}\ge1\) and \(\alpha>0\), depending only on the fixed parameters,
such that initial data satisfying the periodicity and boundary conditions above and
\[
n_{\rm in}\in H^2,\qquad v_{\rm in}\in H^2\cap H_0^1,\qquad
\int_\Omega n_{\rm in}=0,\qquad
\|(n_{\rm in},v_{\rm in})\|_{H^2}\le C_{17}^{-1}
\]
generate a unique global strong solution. The solution has the regularity stated in Theorem~\ref{r:global} and satisfies
\begin{equation}\label{r:split-decay}
\rho\ge\displaystyle \frac12\displaystyle \displaystyle \min_ {[-L,L]}\bar\rho,\qquad
\|(n,v)(t)\|_{H^2}^2\le Ce^{-\alpha t}
\|(n_{\rm in},v_{\rm in})\|_{H^2}^2,\qquad t\ge0,
\end{equation}
\begin{equation}\label{r:split-integral}
\int_0^\infty\left(\|n\|_{H^2}^2+\|v\|_{H^3}^2
+\|\partial_tv\|_{H^1}^2\right)\,\mathrm dt
\le C\|(n_{\rm in},v_{\rm in})\|_{H^2}^2.
\end{equation}
\end{theorem}

\begin{remark}
For fixed \(L,\gamma,\bar\rho(0)\), the threshold
\(\mu_*(\beta)\) decreases strictly with \(\beta\).
For \(\beta<0\) or \(1<\beta<\beta_{\max}\),
the weighted zero-mode energy cancels the
shear--rotation cross terms
(see \eqref{eq:weighted-energy-identity}),
leaving only the nonzero-mode shear contribution.
This improves the viscosity condition from
\(\mu>\mu_*(\beta)\) to \(\mu>\mu_1(\beta)\).
\end{remark}

\begin{remark}
Chen and Ju\cite{ChenJu2025} studied the full compressible
system in a finite channel under small Reynolds and Mach
number conditions. On $\mathbb T\times\mathbb R$,
Huang, Li, and Xu\cite{HuangLiXu2026} obtained a high
Reynolds number stability threshold for homogeneous
compressible Couette flow. Li, Wang, and Zhang\cite{LiWangZhang}
established an $H^4$ stability threshold of size $cRe^{-1}$.
Our results give rotation-dependent viscosity conditions
for exponential stability of a nonuniform steady state
in a finite channel with Dirichlet velocity boundary conditions.
\end{remark}

\begin{remark}
In contrast to the high Reynolds number threshold
results of Chen, Li, Wei, and Zhang
\cite{CLWZ2020} and Chen, Wei, and Zhang
\cite{ChenWeiZhang2024}, our analysis concerns
rotation-dependent viscosity conditions.
The velocity perturbation satisfies homogeneous
Dirichlet boundary conditions, and the stability
estimates are closed by energy methods without
boundary-layer corrections.
\end{remark}

\begin{remark}
With \(L,\gamma,\bar\rho(0),\mu,\mu'\) fixed,
the linear decay rate under \(\mu>\mu_*(\beta)\)
can be chosen as
\[
\alpha(\beta)
=\frac{\mu-\mu_*(\beta)}{2C_1^4}.
\]
Here $C_1$ is chosen in the proof of Theorem~\ref{r:linear-stability}.
It can be chosen uniformly on compact intervals of $\beta$
on which $\mu>\mu_*(\beta)$; see Remark~4.1.
\end{remark}

\section{Preliminaries}\label{r:preliminaries}

Section~\ref{r:section-3} proves linear exponential
stability.
Sections~\ref{r:nonlinear-zero-section}--\ref{r:section-7}
develop the nonlinear energy estimates, which are
closed in Section~\ref{r:closure-section} to prove
global existence and exponential decay.
Section~\ref{r:section-10} treats the improved
viscosity condition.

We first prove the properties of the shear thresholds
stated in Propositions~\ref{r:monotone-new}
and~\ref{r:nonzero-shear}.

\begin{proof}[Proof of Proposition~\ref{r:monotone-new}]
Differentiating \eqref{e3} with respect to $\beta$, we obtain
\[
\partial_\beta\bar\rho(y)
=-\displaystyle \frac{y^2}{2\gamma}\bar\rho(y)^{2-\gamma},
\qquad
\beta_1<\beta_2<\beta_{\max}
\ \Longrightarrow\
\bar\rho_{\beta_1}(y)>\bar\rho_{\beta_2}(y)
\quad(y\ne0).
\]
Take a maximizing sequence for \eqref{r:QE} at \(\beta_2\),
\[
V^{(j)}\in H_0^1(\Omega),\qquad
\|\nabla V^{(j)}\|_{L^2}=1,\qquad
\int_\Omega\bar\rho_{\beta_2}|V_1^{(j)}V_2^{(j)}|
\longrightarrow\mu_\ast(\beta_2)>0.
\]
By Poincar\'e's inequality and \(H_0^1(\Omega)\Subset L^2(\Omega)\), a subsequence satisfies
\[
V^{(j)}\rightharpoonup V\ \text{in }H_0^1(\Omega),\qquad
V^{(j)}\to V\ \text{in }L^2(\Omega),\qquad
\|\nabla V\|_{L^2}\le1.
\]
Strong \(L^2\) convergence implies
\[
|V_1^{(j)}V_2^{(j)}|\longrightarrow |V_1V_2|\quad\text{in }L^1(\Omega).
\]
Hence
\[
\int_\Omega\bar\rho_{\beta_2}|V_1V_2|=\mu_\ast(\beta_2)>0.
\]
By \eqref{r:QE},
\[
\mu_\ast(\beta_2)
\le\mu_\ast(\beta_2)\|\nabla V\|_{L^2}^2
\le\mu_\ast(\beta_2)
\quad\Longrightarrow\quad
\|\nabla V\|_{L^2}=1.
\]
Consequently,
\[
\mu_\ast(\beta_1)-\mu_\ast(\beta_2)
\ge\int_\Omega
(\bar\rho_{\beta_1}-\bar\rho_{\beta_2})|V_1V_2|
>0.
\]
By Poincar\'e's inequality, every \(V\in H_0^1(\Omega)\) satisfies
\[
\left|\int_\Omega
(\bar\rho_{\beta_1}-\bar\rho_{\beta_2})|V_1V_2|\right|
\le
\displaystyle \frac{2L^2}{\pi^2}
\|\bar\rho_{\beta_1}-\bar\rho_{\beta_2}\|_{L^\infty}
\|\nabla V\|_{L^2}^2.
\]
Combining \eqref{r:QE} with the formula for the density derivative gives
\[
\begin{aligned}
|\mu_\ast(\beta_1)-\mu_\ast(\beta_2)|
&\le \displaystyle \frac{2L^2}{\pi^2}
\|\bar\rho_{\beta_1}-\bar\rho_{\beta_2}\|_{L^\infty}\\&\le \displaystyle \frac{2L^2}{\pi^2}
\sup_{\beta\in[\beta_1,\beta_2]}
\|\partial_\beta\bar\rho\|_{L^\infty}
|\beta_1-\beta_2|\\&\le C|\beta_1-\beta_2|.
\end{aligned}
\]
\end{proof}

\begin{proof}[Proof of Proposition~\ref{r:nonzero-shear}]
Normalize the denominator in the definition of \(\mu_1\) to one. Compactness of \(H_0^1(-L,L)\hookrightarrow L^2(-L,L)\) and weak lower semicontinuity give a real maximizer \(\varphi\). By Parseval's identity, \(2|w_1w_2|\le|w|^2\), and \(k^2\ge1\) on the nonzero modes,
\[
 \left|\int_\Omega\bar\rho w_1w_2\right|
 \le\frac12\int_\Omega\bar\rho|w|^2
 \le\mu_1(\beta)\|\nabla w\|_{L^2}^2.
\]
Take \(w=(\varphi\cos x,\varphi\cos x)\) for equality in the positive direction.
Allowing the zero mode, the same estimate with \(k^2\ge0\), and tests \(V=(\varphi,\varphi)\) independent of \(x\), give
\[
 \mu_*(\beta)=\frac12
 \sup_{0\ne\varphi\in H_0^1(-L,L)}
 \frac{\int_{-L}^L\bar\rho|\varphi|^2\,dy}{\int_{-L}^L|\varphi'|^2\,dy}.
\]
At the maximizer for \(\mu_1\), dropping \(\displaystyle \int|\varphi|^2\) from the denominator strictly increases the quotient. If \(\beta\ne0\), then \(\bar\rho<\displaystyle \displaystyle \max_ {[-L,L]}\bar\rho\) almost everywhere. At the same maximizer, the Dirichlet Poincar\'e inequality gives the strict explicit bound. When $\beta=0$, equality is attained by
$\varphi(y)=\cos(\pi y/(2L))$. Finally, \(\bar\rho\to\bar\rho(0)\) uniformly as \(\beta\to0^-\). Squeezing the two quotients between the corresponding constant-density quotients with \(\min\bar\rho\) and \(\max\bar\rho\) gives
\[
 \mu_*(\beta)\to\frac{2L^2 \bar\rho(0)}{\pi^2},\qquad
 \mu_1(\beta)\to\frac{2L^2\bar\rho(0)}{4L^2+\pi^2}.
\]
\end{proof}

\section{Linear energy estimates and exponential decay}\label{r:section-3}
We begin with the basic energy identity, which yields dissipation under the condition $\mu>\mu_*(\beta)$.
\begin{lemma}
Assume \(\mu-\mu_*(\beta)>0\). Then
\begin{equation}\label{e10}
E'(t)+(\mu-\mu_*(\beta))\left\|\nabla v\right\|_{L^2}^2\le0.
\end{equation}
\end{lemma}
\begin{proof}
Multiply \eqref{e5}$_1$ by \(H'(\bar\rho)n\),
\eqref{e5}$_2$ by \(\bar\rho v_1\), and
\eqref{e5}$_3$ by \(\bar\rho v_2\). After integration and summation, the time-derivative terms give $E'(t)$, while the transport terms vanish by periodicity.
The pressure coupling satisfies
\begin{align*}
&\int_\Omega H'(\bar\rho)n\operatorname{div}(\bar\rho v)\,dx\,dy
+\int_\Omega\bar\rho v\cdot\nabla(H'(\bar\rho)n)\,dx\,dy=\int_{\partial\Omega}H'(\bar\rho)n\bar\rho v\cdot\nu\,dS=0.
\end{align*}
Integrating by parts and using the boundary and periodicity conditions gives
\[
\int_\Omega v\cdot[\mu\Delta v+(\mu+\mu')\nabla\diver v]
=-\mu\left\|\nabla v\right\|_{L^2}^2-(\mu+\mu')\left\|\diver v\right\|_{L^2}^2.
\]
Since \((1-\beta)v_1v_2+\beta v_1v_2=v_1v_2\),
\begin{equation}\label{e11}
E'+\mu\left\|\nabla v\right\|_{L^2}^2+(\mu+\mu')\left\|\diver v\right\|_{L^2}^2=-\int_\Omega\rh v_1v_2.
\end{equation}
By \eqref{r:signed-coercive},
\[
E'(t)+(\mu-\mu_{\ast}(\beta))\|\nabla v\|_{L^2}^2
+(\mu+\mu')\|\operatorname{div}v\|_{L^2}^2\le0.
\]
Dropping the nonnegative divergence term gives \eqref{e10}.
\end{proof}
Since the basic energy does not directly dissipate the density, we first introduce a compensating estimate for its horizontal zero mode.
Write
\[
Af(y):=\displaystyle \frac{1}{2\pi}\int_{\mathbb T} f(x,y)\dd x,\qquad f_0=Af,\qquad f_{\ne}=f-f_0.
\]
By periodicity and the boundary conditions, the total perturbation mass is conserved. Hence the zero-total-mass condition gives\[
\begin{aligned}\frac{d}{dt}\int_\Omega n\,dx\,dy=0,\qquad \int_{-L}^L n_0(t,y)\,dy=0.\end{aligned}
\]
Define
\[
W(t,y):=\int_{-L}^y n_0(t,s)\,ds,
\]
then \[
\begin{aligned}W(\pm L)=0,\qquad\partial_yW=n_0.\end{aligned}
\]
Taking the horizontal average of \eqref{e5} gives
\begin{equation}\label{e12}
\begin{cases}
\partial_tn_0+\partial_y(\rh v_{2,0})=0,\\
\partial_tv_{1,0}+(1-\beta)v_{2,0}=\displaystyle \frac\mu\rh\partial_y^2v_{1,0},\\
\partial_tv_{2,0}+\beta v_{1,0}+\partial_y(H'(\rh)n_0)=\displaystyle \frac{2\mu+\mu'}\rh\partial_y^2v_{2,0}.
\end{cases}
\end{equation}
By the first equation in \eqref{e12} and $v_{2,0}(t,-L)=0$, we obtain\[
\begin{aligned}\partial_tW(t,y)=-\bar\rho(y)v_{2,0}(t,y).\end{aligned}
\]
Using \eqref{e12}, \(W|_{y=\pm L}=0\), and \(\partial_yW=n_0\), we obtain
\[
\begin{aligned}
\frac{d}{dt}\int_\Omega v_{2,0}W
&=\int_\Omega H'(\bar\rho)n_0^2-\beta\int_\Omega v_{1,0}W\\
&\quad-(2\mu+\mu')\int_\Omega\partial_yv_{2,0}
\left(\frac{n_0}{\bar\rho}-\frac{\bar\rho'}{\bar\rho^2}W\right)-\int_\Omega\bar\rho v_{2,0}^2.
\end{aligned}
\]
We denote the zero-mode compensating functional by\[
\begin{aligned}I_0:=\int_\Omega v_{2,0}W\,dx\,dy.\end{aligned}
\]We now estimate the remaining terms in the identity for $I_0'$.
\begin{lemma}[Zero-mode compensation]\label{r:zero-compensation}
There exists a constant \(C>0\), depending only on the fixed parameters, such that
\begin{equation}I_0'\ge
\displaystyle \frac12\int_\Omega
H'(\bar\rho(y))\,n_0(t,y)^2\,dx\,dy
-C\|\partial_y v_0\|_{L^2}^2.\label{e13}
\end{equation}
\end{lemma}
\begin{proof}
Poincar\'e's inequality gives
\[
\|W\|_{H^1}\le C\|n_0\|_{L^2},\qquad \|v_0\|_{L^2}\le C\|\partial_yv_0\|_{L^2}.
\]
Hence the preceding identity yields
\[
I_0'\ge\int_\Omega H'(\bar\rho)n_0^2-C\|\partial_yv_0\|_{L^2}\|n_0\|_{L^2}-C\|\partial_yv_0\|_{L^2}^2.
\]
Young's inequality proves \eqref{e13}.
\end{proof}

The zero-trace divergence lifting on the fundamental rectangle  ensures that the constraint set is nonempty. By the wall Poincar\'e inequality and the direct method, minimizing $\|\nabla w\|_{L^2}^2$ over horizontally periodic $H^1$ vector fields with $\operatorname{div}w=f$ and $w|_{y=\pm L}=0$ gives a unique minimizer, denoted by $\operatorname{div}^{-1}f$, for zero-mean $f\in L^2(\Omega)$.
\begin{equation}\label{r:div-inverse-basic}
\operatorname{div}(\operatorname{div}^{-1}f)=f,\qquad
\operatorname{div}^{-1}f|_{y=\pm L}=0,\qquad
\|\operatorname{div}^{-1}f\|_{H^1}\le C\|f\|_{L^2}.
\end{equation}
The variational equation against divergence-free, zero-wall-trace fields gives linearity. By uniqueness and horizontal translation invariance,
\[
A(\operatorname{div}^{-1}f)=\operatorname{div}^{-1}(Af).
\]
The divergence inverse satisfies the following basic estimates. Let $a=a(y)$ be a fixed smooth coefficient. If $Af=0$, then $\int_\Omega af=0$. By the boundedness of the divergence inverse and the two-dimensional Sobolev embedding,\begin{equation}\label{r:div-inverse-weight}
\begin{aligned}\|\operatorname{div}^{-1}(af)\|_{H^1}+\|\operatorname{div}^{-1}(af)\|_{L^4}\leq C\|a\|_{L^\infty}\|f\|_{L^2}.\end{aligned}
\end{equation}By uniqueness and horizontal translation invariance, the divergence inverse commutes with horizontal differentiation:
\[
\partial_x\operatorname{div}^{-1}f=\operatorname{div}^{-1}(\partial_xf).
\]
In particular, for $\partial_x f\in L^2(\Omega)$,\[
\begin{aligned}
\|\operatorname{div}^{-1}(a\partial_xf)\|_{L^2}
&=\|\partial_x\operatorname{div}^{-1}(af)\|_{L^2}\\
&\leq\|\operatorname{div}^{-1}(af)\|_{H^1}
\leq C\|a\|_{L^\infty}\|f\|_{L^2}.
\end{aligned}
\]
Applying \(I-A\) to \eqref{e5} gives
\begin{equation}\label{e17}
\begin{cases}
\partial_tn_{\ne}+y\partial_xn_{\ne}+\operatorname{div}(\bar\rho v_{\ne})=0,\\
\partial_tv_{\ne}+y\partial_xv_{\ne}
+((1-\beta)v_{2,\ne},\beta v_{1,\ne})
+\nabla(H'(\bar\rho)n_{\ne})\\\qquad=\bar\rho^{-1}
[\mu\Delta v_{\ne}+(\mu+\mu')\nabla\operatorname{div}v_{\ne}].
\end{cases}
\end{equation}

Testing \eqref{e17}$_2$ with
\(\operatorname{div}^{-1}(H'(\bar\rho)n_{\ne})\)
and using \eqref{e17}$_1$ gives \eqref{e19}.
Take the negative of the cross term and denote the compensating functional by
\[
I_{\ne}(t):=-\int_\Omega
v_{\ne}\cdot\operatorname{div}^{-1}
 \bigl(H'(\bar\rho)n_{\ne}\bigr)\,dx\,dy.
\]
We now estimate the remaining terms in the identity for $I_{\ne}'$.
\begin{lemma}\label{r:nonzero-compensation}
For sufficiently smooth solutions of \eqref{e17},
\begin{equation}\label{e18}
I_{\ne}'
+\displaystyle \frac12\int_\Omega
\bigl(H'(\bar\rho)\bigr)^2n_{\ne}^2\,dx\,dy
\le C\|\nabla v_{\ne}\|_{L^2}^2.
\end{equation}
\end{lemma}
\begin{proof}
Since the divergence inverse is bounded and linear,
\[
\partial_t\operatorname{div}^{-1}\bigl(H'(\bar\rho)n_{\ne}\bigr)
=\operatorname{div}^{-1}\bigl(H'(\bar\rho)\partial_tn_{\ne}\bigr).
\]
Differentiating $I_{\ne}$ and using \eqref{e17}, we obtain
\begin{align}
I_{\ne}'=&\int_\Omega\nabla(H'(\bar\rho)n_{\ne})\cdot\operatorname{div}^{-1}(H'(\bar\rho)n_{\ne})\notag\\
&-\int_\Omega\bar\rho^{-1}[\mu\Delta v_{\ne}+(\mu+\mu')\nabla\operatorname{div} v_{\ne}]
\cdot\operatorname{div}^{-1}(H'(\bar\rho)n_{\ne})\notag\\
&+\int_\Omega v_{\ne}\cdot\operatorname{div}^{-1}(H'(\bar\rho)\operatorname{div}(\bar\rho v_{\ne}))+\int_\Omega y\partial_xv_{\ne}\cdot\operatorname{div}^{-1}(H'(\bar\rho)n_{\ne})
\notag\\
&+\int_\Omega v_{\ne}\cdot\operatorname{div}^{-1}(y\partial_x(H'(\bar\rho)n_{\ne}))+\int_\Omega((1-\beta)v_{2,\ne},\beta v_{1,\ne})\cdot\operatorname{div}^{-1}(H'(\bar\rho)n_{\ne}).
\label{e19}
\end{align}
The zero wall trace of the divergence inverse gives
\[
\int_\Omega\nabla(H'(\bar\rho)n_{\ne})\cdot\operatorname{div}^{-1}(H'(\bar\rho)n_{\ne})=-\|H'(\bar\rho)n_{\ne}\|_{L^2}^2.
\]
The rotation and background shear coupling satisfies
\[
\begin{aligned}\left|\int_\Omega((1-\beta)v_{2,\ne},\beta v_{1,\ne})\cdot\operatorname{div}^{-1}(H'(\rh)n_{\ne})\right|\leq C\|\nabla v_{\ne}\|_{L^2}\|n_{\ne}\|_{L^2}.\end{aligned}
\]
Integration by parts in the viscous term gives\[
\begin{aligned}
&-\int_\Omega\rh^{-1}[\mu\Delta v_{\ne}+(\mu+\mu')\nabla\operatorname{div}v_{\ne}]\cdot\operatorname{div}^{-1}(H'(\rh)n_{\ne})\\& =\mu\sum_{j=1}^2\int_\Omega\nabla v_{j,\ne}\cdot\nabla[\rh^{-1}\operatorname{div}^{-1}(H'(\rh)n_{\ne})]_j\\ &\quad+(\mu+\mu')\int_\Omega\operatorname{div}v_{\ne}\operatorname{div}[\rh^{-1}\operatorname{div}^{-1}(H'(\rh)n_{\ne})].&\end{aligned}
\]
The boundary terms vanish by the zero wall trace of the divergence inverse. The product rule and the boundedness of the divergence inverse give
\begin{align*}
&\left\|\nabla[\bar\rho^{-1}\operatorname{div}^{-1}(H'(\bar\rho)n_{\ne})]\right\|_{L^2}\le C\left\|n_{\ne}\right\|_{L^2}.
\end{align*}
Hence\[
\begin{aligned}
&\left|\int_\Omega\rh^{-1}[\mu\Delta v_{\ne}+(\mu+\mu')\nabla\operatorname{div}v_{\ne}]\cdot\operatorname{div}^{-1}(H'(\rh)n_{\ne})\right|\leq C\|\nabla v_{\ne}\|_{L^2}\|n_{\ne}\|_{L^2}.\end{aligned}
\]
By \eqref{r:div-inverse-basic} and Poincar\'e's inequality,
\[
\left|\int_\Omega v_{\ne}\cdot\operatorname{div}^{-1}\bigl(H'(\bar\rho)\operatorname{div}(\bar\rho v_{\ne})\bigr)\right|\le C\|\nabla v_{\ne}\|_{L^2}^2.
\]
Since \(\operatorname{div}^{-1}\) commutes with \(\partial_x\), the two shear terms in \eqref{e19} sum to
\[
-\int_\Omega\partial_xv_{\ne}\cdot\left[\operatorname{div}^{-1}(yH'(\bar\rho)n_{\ne})-y\operatorname{div}^{-1}(H'(\bar\rho)n_{\ne})\right],
\]
whose absolute value is at most \(C\|\nabla v_{\ne}\|_{L^2}\|n_{\ne}\|_{L^2}\).
Substituting into \eqref{e19} gives
\[
I_{\ne}'+\|H'(\bar\rho)n_{\ne}\|_{L^2}^2
\le C\|\nabla v_{\ne}\|_{L^2}\|n_{\ne}\|_{L^2}+C\|\nabla v_{\ne}\|_{L^2}^2.
\]
By Young's inequality,
\[
C\|\nabla v_{\ne}\|_{L^2}\|n_{\ne}\|_{L^2}
\le\frac12\|H'(\bar\rho)n_{\ne}\|_{L^2}^2
+C\|\nabla v_{\ne}\|_{L^2}^2.
\]
Rearranging gives \eqref{e18}.
\end{proof}
\begin{proof}[Proof of Theorem~\ref{r:linear-stability}]
By orthogonality of the zero and nonzero modes,
\[
\|n\|_{L^2}^2=\|n_0\|_{L^2}^2+\|n_{\ne}\|_{L^2}^2,
\qquad
\|\nabla v\|_{L^2}^2=\|\partial_yv_0\|_{L^2}^2+\|\nabla v_{\ne}\|_{L^2}^2.
\]
Multiplying \eqref{e13} by \(-1\) and adding \eqref{e18} gives
\begin{align*}
&\displaystyle \frac{\mathrm d}{\mathrm d t}\left[-I_0+I_{\ne}\right]
+\displaystyle \frac12\int_\Omega H'(\bar\rho)n_0^2\dd x\dd y
+\displaystyle \frac12\int_\Omega(H'(\bar\rho))^2n_{\ne}^2\\&\le C\|\partial_y v_0\|_{L^2}^2+C\left\|\nabla v_{\ne}\right\|_{L^2}^2
\le C\left\|\nabla v\right\|_{L^2}^2.
\end{align*}
The positivity of the background weights allows us to choose \(C_1\ge\max\{3,2\mu\}\) so that the following compensation, cross-term, and energy estimates hold.
\begin{align}
&\displaystyle \frac{\mathrm d}{\mathrm d t}\left[-I_0+I_{\ne}\right]+\displaystyle \frac1{C_{1}}\left\|n\right\|_{L^2}^2
\le C_{1}\left\|\nabla v\right\|_{L^2}^2.
\label{e20}
\end{align}
The cross terms satisfy
\[
|I_0|\le\left\|v_0\right\|_{L^2}\left\|W\right\|_{L^2}\le\sqrt2\,L\left\|v_0\right\|_{L^2}\left\|n_0\right\|_{L^2},
\qquad
|I_{\ne}|
\le C_{1}\left\|v_{\ne}\right\|_{L^2}\left\|n_{\ne}\right\|_{L^2}.
\]
Young's inequality, orthogonality of the modes, and the positive lower bounds of the background weights give
\begin{equation}\label{e21}
\left|-I_0+I_{\ne}\right|\le C_{1}E.
\end{equation}
We also have
\[
E\le C_{1}(\|n\|_{L^2}^2+\|\nabla v\|_{L^2}^2).
\]
By \eqref{e21} and \(0<\mu-\mu_*<\mu\),
\begin{equation}\label{e22}
\displaystyle \frac12E\le E+\displaystyle \frac{\mu-\mu_*}{C_{1}^2}(-I_0+I_{\ne})\le\displaystyle \frac32E.
\end{equation}
Multiplying \eqref{e20} by \(\displaystyle\frac{\mu-\mu_*}{C_1^2}\) and adding \eqref{e10} gives
\begin{equation}\label{e23}
\begin{aligned}
&\displaystyle \frac{\mathrm d}{\mathrm d t}
\left[E+\displaystyle \frac{\mu-\mu_*}{C_{1}^2}(-I_0+I_{\ne})\right]+\displaystyle \frac{\mu-\mu_*}{C_{1}^3}
(\|n\|_{L^2}^2+\|\nabla v\|_{L^2}^2)\le0,
\end{aligned}
\end{equation}
Here we used \(1-C_1^{-1}\ge C_1^{-3}\).
By \eqref{e22},
\[
E+\displaystyle \frac{\mu-\mu_*}{C_{1}^2}(-I_0+I_{\ne})
\le\displaystyle \frac{3C_{1}}{2}(\|n\|_{L^2}^2+\|\nabla v\|_{L^2}^2).
\]
Integrating \eqref{e23} gives
\[
\alpha:=\frac{\mu-\mu_*}{2C_1^4},\qquad E(t)\le3e^{-\alpha t}E(0)\le C_{1}e^{-\alpha t}E(0).
\]
\end{proof}

\begin{remark}
Fix \(L,\gamma,\bar\rho(0),\mu,\mu'\), and let
\(\beta_1<\beta_2<\beta_{\max}\), with \(\mu>\mu_*(\beta_1)\).
The constant \(C_1\) can be chosen uniformly on \([\beta_1,\beta_2]\), so
\begin{equation}\label{eq:monotone-decay-rate}
\alpha(\beta)=\frac{\mu-\mu_*(\beta)}{2C_1^4},\qquad E(t)\le3e^{-\alpha(\beta)t}E(0).
\end{equation}
By Proposition~\ref{r:monotone-new},
\(\alpha\) is strictly increasing in \(\beta\).
\end{remark}

\section{Nonlinear a priori estimates and zeroth-order energy}
\label{r:nonlinear-zero-section}

Suppose \(\mu>\mu_*\) and set
\(\xi=\min\{1,\mu-\mu_*\}\).
Let \((n,v)\) be a strong solution on \([0,T]\)
with the regularity of Theorem~\ref{r:global},
satisfying the periodicity, wall, and zero-total-mass
conditions.

Assume
\[
\sup_{0\le t\le T}\|(n,v)(t)\|_{H^2}
\le \frac{\xi}{C_6}.
\]
The constants \(C_2,C_3,C_6\) depend only on the
fixed parameters and are chosen in this order below.
The two-dimensional Sobolev embedding gives
\begin{equation}\label{r:embed}
\|n\|_{L^\infty}+\|v\|_{L^\infty}
+\|\nabla n\|_{L^4}+\|\nabla v\|_{L^4}
\le C\|(n,v)\|_{H^2},
\end{equation}and
\[
\|n\|_{L^4}+\|v\|_{L^4}
\le C(\|n\|_{H^1}+\|v\|_{H^1}).
\]
We require \(C_6\ge8C_3^7\) and choose it sufficiently
large, after \(C_3\) has been fixed, so that
\[
\|n\|_{L^\infty}
\le\frac{C\xi}{C_6}
\le\frac12\min_{[-L,L]}\bar\rho,
\qquad
\rho\ge\frac12\min_{[-L,L]}\bar\rho.
\]

The linear energy calculation in
Section~\ref{r:section-3}, together with periodicity
and the homogeneous Dirichlet boundary conditions,
gives
\[
\partial_tE+\mu\|\nabla v\|_{L^2}^2
+(\mu+\mu')\|\operatorname{div}v\|_{L^2}^2
=-\int_\Omega\bar\rho v_1v_2
+\int_\Omega H'(\bar\rho)nF
+\int_\Omega\bar\rho v\cdot G.
\]
The nonlinear continuity term satisfies
\[
\begin{aligned}
\int_\Omega H'(\rh)nF
&=-\int_\Omega H'(\rh)n\operatorname{div}(nv)\\
&=-\frac12\int_\Omega H'(\rh)n^2\operatorname{div}v
+\frac12\int_\Omega n^2v\cdot\nabla H'(\rh).
\end{aligned}
\]
Here we used integration by parts, periodicity,
and the homogeneous Dirichlet boundary conditions.
It follows that
\[
\begin{aligned}
\left|\int_\Omega H'(\rh)nF\right|
&\le C\|\nabla v\|_{L^2}\|n\|_{L^4}^2
+C\|v\|_{L^\infty}\|n\|_{L^2}^2\\
&\le C\|(n,v)\|_{H^2}
\bigl(\|n\|_{L^2}^2+\|\nabla v\|_{L^2}^2\bigr).
\end{aligned}
\]
For the velocity convection term,
\[
\begin{aligned}
\left|\int_\Omega\bar\rho v\cdot(v\cdot\nabla v)\right|
&\le C\|v\|_{L^\infty}\|v\|_{L^2}
\|\nabla v\|_{L^2}\\
&\le C\|(n,v)\|_{H^2}\|\nabla v\|_{L^2}^2.
\end{aligned}
\]
Taylor's formula gives
\[
\|H(\rho)-H(\bar\rho)-H'(\bar\rho)n\|_{L^2}
\le C\|n\|_{H^2}\|n\|_{L^2}.
\]
Integrating the pressure remainder by parts and using
\[
\|\operatorname{div}(\bar\rho v)\|_{L^2}
\le C\|\nabla v\|_{L^2},
\]
we obtain
\[
\begin{aligned}
&\left|\int_\Omega\bar\rho v\cdot
\nabla[H(\rho)-H(\bar\rho)-H'(\bar\rho)n]\right|\le C\|(n,v)\|_{H^2}
\bigl(\|n\|_{L^2}^2+\|\nabla v\|_{L^2}^2\bigr).
\end{aligned}
\]
For the viscosity coefficient perturbation,
\[
\begin{aligned}
&-\int_\Omega\frac n\rho v\cdot
[\mu\Delta v+(\mu+\mu')\nabla\operatorname{div}v]\\
&=\mu\int_\Omega\frac n\rho|\nabla v|^2
+(\mu+\mu')\int_\Omega\frac n\rho
(\operatorname{div}v)^2+\mu\int_\Omega\nabla\left(\frac n\rho\right)
\cdot(v_1\nabla v_1+v_2\nabla v_2)\\
&\quad+(\mu+\mu')\int_\Omega
\left[\nabla\left(\frac n\rho\right)\cdot v\right]
\operatorname{div}v,
\end{aligned}
\]
where
\[
\left\|\frac n\rho\right\|_{L^\infty}
+\left\|\nabla\left(\frac n\rho\right)\right\|_{L^4}
\le C\|(n,v)\|_{H^2}.
\]
It follows that
\[
\begin{aligned}
&\left|\int_\Omega\frac n\rho v\cdot
[\mu\Delta v+(\mu+\mu')\nabla\operatorname{div}v]\right|\le C\|(n,v)\|_{H^2}\|\nabla v\|_{L^2}^2.
\end{aligned}
\]
Combining these estimates with the basic energy
identity and using \eqref{r:signed-coercive} gives
\begin{equation}\label{r:basic}
\partial_tE+(\mu-\mu_*)\|\nabla v\|_{L^2}^2
\le C\|(n,v)\|_{H^2}
\bigl(\|n\|_{L^2}^2+\|\nabla v\|_{L^2}^2\bigr).
\end{equation}

Retain the definitions of $W$ and $I_0$ from
Section~\ref{r:section-3}.
Taking the horizontal average of \eqref{r:material}$_1$
and integrating from $-L$ to $y$, we obtain
\[
\partial_tW=-\bar\rho v_{2,0}-A(nv_2).
\]
Testing the horizontal average of the vertical component of \eqref{r:material}$_2$ with $W$ yields
\begin{equation}\label{r:zero-id}
\begin{aligned}
\partial_t(-I_0)
={}&-\int_\Om H'(\rh)n_0^2
+\beta\int_\Om v_{1,0}W-(2\mu+\mu')\int_\Om
\rh^{-1}\partial_y^2v_{2,0}W
\\
&+\int_\Om\rh v_{2,0}^2-\int_\Om G_2W+\int_\Om v_{2,0}nv_2.
\end{aligned}
\end{equation}
The linear terms in \eqref{r:zero-id} satisfy the
estimates of Lemma~\ref{r:zero-compensation}.
The nonlinear cross term from the continuity
equation satisfies
\[
\begin{aligned}
\left|\int_\Omega v_{2,0}nv_2\right|
&\le\|n\|_{L^\infty}
\|v_{2,0}\|_{L^2}\|v_2\|_{L^2}\\
&\le\|n\|_{L^\infty}\|v\|_{L^2}^2\\
&\le C\|(n,v)\|_{H^2}\|\nabla v\|_{L^2}^2.
\end{aligned}
\]
For every horizontally periodic test function
\(\psi=(\psi_1,\psi_2)\in H_0^1(\Omega;\mathbb R^2)\),
integration by parts and Taylor's formula give
\begin{equation}\label{r:G-test}
\left|\int_\Omega G\cdot\psi\right|
\le C\|(n,v)\|_{H^2}
\bigl(\|n\|_{L^2}+\|\nabla v\|_{L^2}\bigr)
\|\psi\|_{H^1}.
\end{equation}
Here
\[
\|\rho^{-1}-\bar\rho^{-1}\|_{L^\infty}
+\|\nabla(\rho^{-1}-\bar\rho^{-1})\|_{L^4}
\le C\|n\|_{H^2}.
\]
For the viscous contribution, integration by
parts gives
\[
\begin{aligned}
&\int_\Omega(\rho^{-1}-\bar\rho^{-1})
[\mu\Delta+(\mu+\mu')\nabla\operatorname{div}]
v\cdot\psi\\
&=-\mu\sum_{i=1}^2\int_\Omega
\nabla v_i\cdot
\nabla[(\rho^{-1}-\bar\rho^{-1})\psi_i]-(\mu+\mu')\int_\Omega
\operatorname{div}v\,
\operatorname{div}[(\rho^{-1}-\bar\rho^{-1})\psi].
\end{aligned}
\]
The coefficient estimate and
\(H^1\hookrightarrow L^4\) yield the bound in
\eqref{r:G-test}. Taking \(\psi=(0,W)\), we obtain
\[
\left|\int_\Omega G_2W\right|
\le C\|(n,v)\|_{H^2}
\bigl(\|n\|_{L^2}^2+\|\nabla v\|_{L^2}^2\bigr),
\]
since \(\|W\|_{H^1}\le C\|n_0\|_{L^2}\).
Applying \eqref{r:G-test} with $\psi=(0,W)$ to \eqref{r:zero-id}, and using Lemma~\ref{r:zero-compensation}, $\|W\|_{H^1}\le C\|n_0\|_{L^2}$, and the bound for $\int_\Omega v_{2,0}nv_2$, gives
\begin{equation}\label{r:zero}
\begin{aligned}
\partial_t(-I_0)+C^{-1}\|n_0\|_{L^2}^2
&\le C\|\partial_yv_0\|_{L^2}^2+C\|(n,v)\|_{H^2}
\bigl(\|n\|_{L^2}^2+\|\nabla v\|_{L^2}^2\bigr).
\end{aligned}
\end{equation}
For the nonzero modes, applying \eqref{r:G-test}
with
\(\psi=\operatorname{div}^{-1}(H'(\bar\rho)n_{\ne})\)
and using Lemma~\ref{r:nonzero-compensation},
together with
\[
\|F-AF\|_{L^2}
\le C\|(n,v)\|_{H^2}\|\nabla v\|_{L^2},
\]
yield
\begin{equation}\label{eq:nonzero-compensation-nonlinear}
\begin{aligned}
\partial_tI_{\ne}+C^{-1}\|n_{\ne}\|_{L^2}^2
&\le C\|\nabla v_{\ne}\|_{L^2}^2+C\|(n,v)\|_{H^2}
\bigl(\|n\|_{L^2}^2+\|\nabla v\|_{L^2}^2\bigr).
\end{aligned}
\end{equation}
Moreover,
\[
|I_0|+|I_{\ne}|\le CE.
\]
Adding \eqref{r:zero} and
\eqref{eq:nonzero-compensation-nonlinear},
and using orthogonality, we choose \(C_2\ge1\)
sufficiently large so that
\[
\begin{aligned}
&\partial_t(-I_0+I_{\ne})
+\frac{1}{2C_2}\|n_0\|_{L^2}^2
+\frac{1}{2C_2^2}\|n_{\ne}\|_{L^2}^2\\
&\le C_2\left(
\|\partial_yv_0\|_{L^2}^2
+\|\nabla v_{\ne}\|_{L^2}^2\right)+C_2\|(n,v)\|_{H^2}
\left(\|n\|_{L^2}^2+\|\nabla v\|_{L^2}^2\right).
\end{aligned}
\]
Since \(C_2\ge1\), the density terms satisfy
\[
\frac1{2C_2}\|n_0\|_{L^2}^2
+\frac1{2C_2^2}\|n_{\ne}\|_{L^2}^2
\ge\frac1{2C_2^2}\|n\|_{L^2}^2.
\]
We also require
\[
|-I_0+I_{\ne}|\le C_2E.
\]
Choose \(C_2\) to bound the constants in
\eqref{r:embed} and \eqref{r:basic}, and to ensure
the preceding cross-term estimate.
Once \(C_2\) is fixed, choose
\(C_3\ge\max\{2,C_2\}\) sufficiently large to
dominate the preceding constants and to satisfy
\begin{equation}\label{eq:C3-choice}
\frac{C\xi}{C_3^4}
\le\frac{\mu-\mu_*(\beta)}{2}.
\end{equation}
The horizontal compensation term satisfies
\[
\left|\int_\Omega\partial_x^jv\cdot\operatorname{div}^{-1}
 (H'(\bar\rho)\partial_x^jn)\right|
 \le C_{2}\int_\Omega\bigl(H'(\bar\rho)|\partial_x^jn|^2+
 \bar\rho|\partial_x^jv|^2\bigr),\qquad j=1,2,
\]and
\[
\displaystyle \frac{\xi C_{2}}{C_{3}^4}\le\displaystyle \frac14,\qquad
\xi-\displaystyle \frac{\xi C_{2}}{C_{3}^4}\ge\displaystyle \frac{3\xi}{4}.
\]
Then
\begin{equation}\label{r:S0}
\partial_t(-I_0+I_{\ne})
+\displaystyle \frac1{2C_{3}^2}\|n\|_{L^2}^2
\le C_{3}\|\nabla v\|_{L^2}^2
+C_{3}\|(n,v)\|_{H^2}
\bigl(\|n\|_{L^2}^2+\|\nabla v\|_{L^2}^2\bigr).
\end{equation}
Since \(0<\xi\le1\),
\[
\left|\displaystyle \frac{\xi}{C_{3}^4}(-I_0+I_{\ne})\right|
\le\displaystyle \frac{\xi C_{2}}{C_{3}^4}E
\le\displaystyle \frac12E.
\]
Therefore,
\[
\displaystyle \frac12E
\le E+\displaystyle \frac{\xi}{C_{3}^4}(-I_0+I_{\ne})
\le\displaystyle \frac32E.
\]
Multiplying \eqref{r:S0} by \(\displaystyle\frac{\xi}{C_3^4}\) and adding \eqref{r:basic} gives
\[
\begin{aligned}
&\partial_t\left[E+\displaystyle \frac\xi{C_{3}^4}(-I_0+I_{\ne})\right]
+\left[\mu-\mu_*-\displaystyle \frac\xi{C_{3}^3}-2C_{3}\|(n,v)\|_{H^2}\right]\|\nabla v\|_{L^2}^2\\& +\left[\displaystyle \frac\xi{2C_{3}^6}-2C_{3}\|(n,v)\|_{H^2}\right]\|n\|_{L^2}^2\le0.
\end{aligned}
\]
Since $C_6\ge8C_3^7$, the a priori assumption
$\|(n,v)\|_{H^2}\le\xi/C_6$ gives
\[
2C_{3}\|(n,v)\|_{H^2}\le\displaystyle \frac\xi{4C_{3}^6},\qquad
\displaystyle \frac\xi{C_{3}^3}\le\displaystyle \frac{\mu-\mu_*}{4}.
\]
Substituting gives
\begin{equation}\label{r:E0}
\partial_t\left[
E+\displaystyle \frac{\xi}{C_{3}^4}(-I_0+I_{\ne})\right]
+\displaystyle \frac{\mu-\mu_*}2\|\nabla v\|_{L^2}^2
+\displaystyle \frac{\xi}{4C_{3}^6}\|n\|_{L^2}^2
\le0.
\end{equation}

\section{Higher-order nonlinear energy estimates}
\label{r:section-7}
\label{sec:four-group-energy}

We continue to assume the a priori smallness
condition from Section~\ref{r:nonlinear-zero-section}.
\eqref{r:material}$_1$ gives
\begin{equation}\label{r:nt-exact}
\partial_tn
=-y\partial_xn-v\cdot\nabla n
-\rho\operatorname{div}v-\partial_y\rh\,v_2.
\end{equation}
The two-dimensional Sobolev embedding and the product
rule give
\begin{align*}
\|v\cdot\nabla n\|_{L^2}
&\le\|v\|_{L^4}\|\nabla n\|_{L^4}\le C\|n\|_{H^2}\|\nabla v\|_{L^2},
\end{align*}
and
\[
\|\nabla(v\cdot\nabla n)\|_{L^2}
\le C\|v\|_{H^2}\|n\|_{H^2},
\qquad
\|\nabla(\rho\operatorname{div}v)\|_{L^2}
\le C\|v\|_{H^2}.
\]
Therefore,
\begin{equation}\label{r:nt}
\begin{cases}
\|\partial_tn\|_{L^2}
\le C(\|n\|_{H^1}+\|v\|_{H^1}),\\
\|\partial_tn\|_{H^1}
\le C(\|n\|_{H^2}+\|v\|_{H^2}),\\
\|\partial_tv\|_{L^2}
\le C(\|n\|_{H^1}+\|v\|_{H^2}).
\end{cases}
\end{equation}
Expanding \(G\) in \eqref{r:material}$_2$ and
multiplying by \(\rho\), we obtain
\[
\begin{aligned}
&[\mu\Delta+(\mu+\mu')\nabla\operatorname{div}]v\\
&=\rho\bigl\{
\partial_tv+y\partial_xv+v\cdot\nabla v
+((1-\beta)v_2,\beta v_1)
+\nabla[H(\rho)-H(\rh)]
\bigr\}.
\end{aligned}
\]
We use the following estimates:
\[
\|\rho\partial_tv\|_{H^1}
\le C\|\partial_tv\|_{H^1},
\qquad
\|v\cdot\nabla v\|_{H^1}
\le C\|v\|_{H^2}^2,
\]
and
\[
\|\rho\nabla[H(\rho)-H(\rh)]\|_{H^1}
\le C\|n\|_{H^2}.
\]
The standard elliptic estimate gives
\begin{equation}\label{r:elliptic}
\begin{cases}
\|v\|_{H^2}
\le C\bigl(
\|\partial_tv\|_{L^2}
+\|n\|_{H^1}+\|v\|_{H^1}
\bigr),\\
\|v\|_{H^3}
\le C\bigl(
\|\partial_tv\|_{H^1}
+\|n\|_{H^2}+\|v\|_{H^2}
\bigr).
\end{cases}
\end{equation}

We introduce the energy and dissipation functionals
used in the higher-order estimates.
\label{r:energy-dissipation}

The zeroth-order energy and dissipation are
\begin{equation}\label{eq:fg-zero}
\widetilde E
=E+\frac{\xi}{C_3^4}(-I_0+I_{\ne}),
\qquad
D_0=\|n\|_{L^2}^2+\|\nabla v\|_{L^2}^2.
\end{equation}
Let \(C_4\ge1\) depend only on the fixed parameters,
to be chosen sufficiently large below.
The first-order spatial energy and dissipation are
\[
E_1
=\frac12\int_\Omega
\bigl[
H'(\bar\rho)(\partial_xn)^2
+\rho|\partial_xv|^2
\bigr]-\frac{\xi}{C_3^4}
\int_\Omega\partial_xv\cdot
\operatorname{div}^{-1}
\bigl(H'(\bar\rho)\partial_xn\bigr)
+\frac{\xi}{4C_4^2}\|\partial_yn\|_{L^2}^2,\]and\[
D_1
=\|\partial_xn\|_{L^2}^2
+\|\nabla\partial_xv\|_{L^2}^2
+\frac1{4C_4^2}\|\partial_yn\|_{L^2}^2.
\]
The time-derivative energy and dissipation are
\[
E_2=\displaystyle \frac12\int_\Omega[H'(\bar\rho)(\partial_tn)^2+\rho|\partial_tv|^2],\qquad
 D_2=\|\nabla\partial_tv\|_{L^2}^2.
\]
The second-order spatial energy and dissipation are
\begin{align*}
E_3&=\displaystyle \frac12\int_\Omega[H'(\bar\rho)(\partial_x^2n)^2+\rho|\partial_x^2v|^2]
-\displaystyle \frac{\xi}{C_{3}^4}\int_\Omega\partial_x^2v\cdot\operatorname{div}^{-1}(H'(\bar\rho)\partial_x^2n)\\
&\quad +\displaystyle \frac{\xi}{8C_{4}^2}\|\partial_x\partial_yn\|_{L^2}^2
+\displaystyle \frac{\xi}{64C_{4}^4}\|\partial_y^2n\|_{L^2}^2,\end{align*}and\[
D_3=\|\partial_x^2n\|_{L^2}^2+\|\nabla\partial_x^2v\|_{L^2}^2
+\displaystyle \frac1{8C_{4}^2}\|\partial_x\partial_yn\|_{L^2}^2
+\displaystyle \frac1{64C_{4}^4}\|\partial_y^2n\|_{L^2}^2.
\]
Since \(\bar\rho\) depends only on \(y\),
\[
A(H'(\bar\rho)\partial_xn)=A(H'(\bar\rho)\partial_x^2n)=0.
\]
For \(j=1,2\),
\[
\left|\int_\Omega\partial_x^jv\cdot\operatorname{div}^{-1}(H'(\bar\rho)\partial_x^jn)\right|
\le C\|\partial_x^jv\|_{L^2}\|\partial_x^jn\|_{L^2}.
\]
By the definitions and the Poincar\'e inequality,\[
\|n\|_{H^1}^2\leq C(D_0+4C_4^2D_1),\qquad \|\partial_tv\|_{H^1}^2\leq CD_2,\]and\[ \|n\|_{H^2}^2\leq C(D_0+4C_4^2D_1+64C_4^4D_3).
\]By \eqref{r:elliptic},\[
\|v\|_{H^2}^2\leq C(D_0+4C_4^2D_1+D_2),\]and\[\|v\|_{H^3}^2\leq C(D_0+4C_4^2D_1+D_2+64C_4^4D_3).
\]
Consequently,
\begin{equation}\label{eq:fg-recovery}
\|n\|_{H^2}^2+\|v\|_{H^3}^2+\|\partial_tv\|_{H^1}^2
\le C(1+C_{4}^4)\sum_{i=0}^3D_i.
\end{equation}

Differentiating \eqref{r:material}$_1$ once and twice
with respect to \(x\) gives
\[
(\partial_t+y\partial_x+v\cdot\nabla)\partial_xn
+\rho\operatorname{div}\partial_xv+\partial_xv\cdot\nabla\rho
=-\partial_xn\operatorname{div}v,\]and\[
(\partial_t+y\partial_x+v\cdot\nabla)\partial_x^2n
+\rho\operatorname{div}\partial_x^2v+\partial_x^2v\cdot\nabla\rho=-\partial_x^2n\operatorname{div}v
-2\partial_xv\cdot\nabla\partial_xn-2\partial_xn\operatorname{div}\partial_xv.
\]
From \eqref{r:material}$_2$, we obtain
\begin{align*}
&(\partial_t+y\partial_x+v\cdot\nabla)\partial_xv
+((1-\beta)\partial_xv_2,\beta\partial_xv_1)
+\partial_xv\cdot\nabla v+\nabla(H'(\bar\rho)\partial_xn)\\
&=\rho^{-1}[\mu\Delta+(\mu+\mu')\nabla\operatorname{div}]\partial_xv
-\nabla\{[H'(\rho)-H'(\bar\rho)]\partial_xn\}
\\&\quad+\partial_x(\rho^{-1})[\mu\Delta+(\mu+\mu')\nabla\operatorname{div}]v,\end{align*}and\begin{align*}
&(\partial_t+y\partial_x+v\cdot\nabla)\partial_x^2v
+((1-\beta)\partial_x^2v_2,\beta\partial_x^2v_1)
+\partial_x^2v\cdot\nabla v+\nabla(H'(\bar\rho)\partial_x^2n)\\
&=\rho^{-1}[\mu\Delta+(\mu+\mu')\nabla\operatorname{div}]\partial_x^2v+\partial_x^2(\rho^{-1})[\mu\Delta+(\mu+\mu')\nabla\operatorname{div}]v
-2\partial_xv\cdot\nabla\partial_xv\\
&\quad
+2\partial_x(\rho^{-1})[\mu\Delta+(\mu+\mu')\nabla\operatorname{div}]\partial_xv
-\nabla\{[H'(\rho)-H'(\bar\rho)]\partial_x^2n+H''(\rho)(\partial_xn)^2\}
\end{align*}
Testing the differentiated equations with \(H'(\bar\rho)\partial_x^jn\) and \(\rho\partial_x^jv\) gives
\[
\begin{aligned}
&\int_\Omega H'(\rh)\partial_x^jn(\partial_t+y\partial_x+v\cdot\nabla)\partial_x^jn \\&=\frac12\frac{d}{dt}\int_\Omega H'(\rh)(\partial_x^jn)^2-\frac12\int_\Omega[H'(\rh)\operatorname{div}v+v_2\partial_yH'(\rh)](\partial_x^jn)^2,\end{aligned}
\]and
\[
\begin{aligned}\int_\Omega\rho\partial_x^jv\cdot(\partial_t+y\partial_x+v\cdot\nabla)\partial_x^jv=\frac12\frac{d}{dt}\int_\Omega\rho|\partial_x^jv|^2.\end{aligned}
\]
The pressure terms cancel:\[
\begin{aligned}\int_\Omega H'(\rh)\partial_x^jn\operatorname{div}(\rho\partial_x^jv)+\int_\Omega\rho\partial_x^jv\cdot\nabla(H'(\rh)\partial_x^jn)=\int_{\partial\Omega}\rho H'(\rh)\partial_x^jn\partial_x^jv\cdot\nu=0.\end{aligned}
\]
The viscous term satisfies
\[
\begin{aligned}\int_\Omega\partial_x^jv\cdot[\mu\Delta+(\mu+\mu')\nabla\operatorname{div}]\partial_x^jv =-\mu\|\nabla\partial_x^jv\|_{L^2}^2-(\mu+\mu')\|\operatorname{div}\partial_x^jv\|_{L^2}^2.\end{aligned}
\]
Since \(\partial_x\bar\rho=0\),
\[
\partial_x H(\rho)-H'(\bar\rho)\partial_x n
 = [H'(\rho)-H'(\bar\rho)]\partial_x n,\]and\[
\partial_x^2 H(\rho)-H'(\bar\rho)\partial_x^2 n
 = [H'(\rho)-H'(\bar\rho)]\partial_x^2 n
    +H''(\rho)(\partial_x n)^2.
\]
Integration by parts in the pressure remainder gives\[
\begin{aligned}-\int_\Omega\rho\partial_x^jv\cdot\nabla[\partial_x^jH(\rho)-H'(\rh)\partial_x^jn] =\int_\Omega[\partial_x^jH(\rho)-H'(\rh)\partial_x^jn]\operatorname{div}(\rho\partial_x^jv).\end{aligned}
\]Since $\partial_x^jv=0$ at the walls, the boundary term vanishes. We also have
\[
\|[H'(\rho)-H'(\rh)]\partial_xn\|_{L^2}\leq C\|n\|_{H^2}\|\partial_xn\|_{L^2},\qquad \|\operatorname{div}(\rho\partial_x^jv)\|_{L^2}\leq C\|\nabla\partial_x^jv\|_{L^2}\]and\[\|[H'(\rho)-H'(\rh)]\partial_x^2n+H''(\rho)(\partial_xn)^2\|_{L^2}\leq C\|n\|_{H^2}^2.
\]
Consequently,
\[
\left|\int_\Omega\rho\partial_x^jv\cdot\nabla\partial_x^j
 [H(\rho)-H(\bar\rho)-H'(\bar\rho)n]\right|
 \le C\|(n,v)\|_{H^2}\sum_{i=0}^3D_i,
\]and
\[
\begin{aligned}
&\left|\int_\Omega H'(\rh)\partial_x^2n\,\partial_xv\cdot\nabla\partial_xn\right|+\left|\int_\Omega H'(\rh)\partial_x^2n\,\partial_xn\operatorname{div}\partial_xv\right|+\left|\int_\Omega\rho\partial_x^2v\cdot(\partial_xv\cdot\nabla\partial_xv)\right|\\ &\leq C(\|n\|_{H^2}^2+\|v\|_{H^2}^2)\|v\|_{H^3}.\end{aligned}
\]
The bound \(\|\nabla v\|_{L^\infty}\le C\|v\|_{H^3}\), together with \eqref{eq:fg-recovery}, gives the same nonlinear bound.
The coefficient derivatives are
\[
\partial_x(\rho^{-1})=-\rho^{-2}\partial_xn,\qquad
\partial_x^2(\rho^{-1})=-\rho^{-2}\partial_x^2n+2\rho^{-3}(\partial_xn)^2.
\]
Consequently,
\[
\|\partial_x(\rho^{-1})\|_{L^4}+\|\partial_x^2(\rho^{-1})\|_{L^2}
\le C\|n\|_{H^2}.
\]
The viscosity coefficient term with one horizontal derivative satisfies
\begin{align*}
&\left|\int_\Omega\rho\partial_xv\cdot\partial_x(\rho^{-1})
[\mu\Delta+(\mu+\mu')\nabla\operatorname{div}]v\right|\\
&\le C\|\partial_x(\rho^{-1})\|_{L^4}
\|[\mu\Delta+(\mu+\mu')\nabla\operatorname{div}]v\|_{L^2}
\|\partial_xv\|_{L^4}
\le C\|n\|_{H^2}\|v\|_{H^2}^2.
\end{align*}and
\[
\begin{aligned}
&\left|\int_\Omega2\rho\partial_x^2v\cdot\partial_x(\rho^{-1})[\mu\Delta+(\mu+\mu')\nabla\operatorname{div}]\partial_xv\right|\\ &+\left|\int_\Omega\rho\partial_x^2v\cdot\partial_x^2(\rho^{-1})[\mu\Delta+(\mu+\mu')\nabla\operatorname{div}]v\right|\\& \leq C\|n\|_{H^2}\|v\|_{H^3}^2.\end{aligned}
\]
By \eqref{eq:fg-recovery}, all these terms are bounded by
\(\displaystyle C\|(n,v)\|_{H^2}\sum_{i=0}^3D_i\). Substitute \(\rho=\bar\rho+n\) in the shear term and use Sobolev embedding and Poincar\'e's inequality to obtain
\[
\left|\int_\Omega n\,\partial_x^jv_1\,\partial_x^jv_2\right|
\le C\|n\|_{H^2}\|\nabla\partial_x^jv\|_{L^2}^2.
\]
Applying \eqref{r:signed-coercive} to \(\partial_x^jv\) gives
\[
\begin{aligned}
&\mu\|\nabla\partial_x^jv\|_{L^2}^2
+(\mu+\mu')\|\operatorname{div}\partial_x^jv\|_{L^2}^2
+\int_\Omega\rho\,\partial_x^jv_1\,\partial_x^jv_2\\
&\ge(\mu-\mu_{\ast}(\beta))\|\nabla\partial_x^jv\|_{L^2}^2
+(\mu+\mu')\|\operatorname{div}\partial_x^jv\|_{L^2}^2
-C\|n\|_{H^2}\|\nabla\partial_x^jv\|_{L^2}^2 .
\end{aligned}
\]
Dropping the remaining nonnegative divergence term and including the last term in the nonlinear bound gives
\begin{equation}\label{eq:fg-horizontal-basic}
\begin{aligned}
&\partial_t\left\{\displaystyle \frac12\int_\Omega[H'(\bar\rho)(\partial_x^jn)^2+\rho|\partial_x^jv|^2]\right\}
+[\mu-\mu_*(\beta)]\|\nabla\partial_x^jv\|_{L^2}^2\le C\|(n,v)\|_{H^2}\sum_{i=0}^3D_i.
\end{aligned}
\end{equation}
For $j=1,2$, differentiating the horizontal cross term in time and substituting the equations obtained by applying $\partial_x^j$ to \eqref{r:material}, we obtain\[
\begin{aligned}
&\partial_t\left[-\int_\Omega\partial_x^jv\cdot\operatorname{div}^{-1}(H'(\rh)\partial_x^jn)\right]\\ &=\int_\Omega((1-\beta)\partial_x^jv_2,\beta\partial_x^jv_1)\cdot\operatorname{div}^{-1}(H'(\rh)\partial_x^jn)-\int_\Omega\partial_x^jG\cdot\operatorname{div}^{-1}(H'(\rh)\partial_x^jn)\\ &\quad-\int_\Omega\rh^{-1}[\mu\Delta+(\mu+\mu')\nabla\operatorname{div}]\partial_x^jv\cdot\operatorname{div}^{-1}(H'(\rh)\partial_x^jn)\\ &\quad{}+\int_\Omega\partial_x^jv\cdot\operatorname{div}^{-1}(H'(\rh)\operatorname{div}(\rh\partial_x^jv))+\int_\Omega y\partial_x^{j+1}v\cdot\operatorname{div}^{-1}(H'(\rh)\partial_x^jn)\\& \quad{}-\int_\Omega\partial_x^{j+1}v\cdot\operatorname{div}^{-1}(yH'(\rh)\partial_x^jn)-\int_\Omega\partial_x^jv\cdot\operatorname{div}^{-1}(H'(\rh)\partial_x^jF)-\|H'(\rh)\partial_x^jn\|_{L^2}^2.\end{aligned}
\]
We also have
\[
A\bigl(H'(\bar\rho)\operatorname{div}(\bar\rho\partial_x^jv)\bigr)
=H'(\bar\rho)\partial_y(\bar\rho A\partial_x^jv_2)=0.
\]
The rotation, viscous, and shear terms satisfy the first
bound below, while the term involving
$H'(\bar\rho)\operatorname{div}(\bar\rho\partial_x^jv)$
satisfies the second:
\begin{equation}\label{eq:fg-horizontal-cross-linear}
C\|\nabla\partial_x^jv\|_{L^2}\|\partial_x^jn\|_{L^2},\qquad
C\|\nabla\partial_x^jv\|_{L^2}^2.
\end{equation}

The horizontal derivative of the nonlinear continuity term is\[\partial_xF=-\partial_xv\cdot\nabla n-v\cdot\nabla\partial_xn-\partial_xn\operatorname{div}v-n\operatorname{div}\partial_xv.
\]
H\"older's inequality and Sobolev embedding yield
\begin{equation}\label{r:common-mass-commutators}
\|F\|_{L^2}+\|\partial_xF\|_{L^2}
\le C\|(n,v)\|_{H^2}(\|n\|_{H^2}+\|v\|_{H^2}).
\end{equation}
Since \(A(H'(\bar\rho)\partial_x^{j-1}(F-AF))=0\),
\[
\operatorname{div}^{-1}(H'(\bar\rho)\partial_x^jF)
=\partial_x\operatorname{div}^{-1}(H'(\bar\rho)\partial_x^{j-1}(F-AF)),\]and\[
\|\operatorname{div}^{-1}(H'(\bar\rho)\partial_x^jF)\|_{L^2}
\le C\|\partial_x^{j-1}(F-AF)\|_{L^2},\]and\[
\|\partial_x(v\cdot\nabla v)\|_{L^2}\leq C\|v\|_{H^2}^2,\qquad \|\partial_x^2(v\cdot\nabla v)\|_{L^2}\leq C\|v\|_{H^2}\|v\|_{H^3}.
\]
Integration by parts and the zero wall trace of the divergence inverse give\[
\begin{aligned}
&\int_\Omega\nabla[\partial_x^jH(\rho)-H'(\rh)\partial_x^jn]\cdot\operatorname{div}^{-1}(H'(\rh)\partial_x^jn)\\& =-\int_\Omega[\partial_x^jH(\rho)-H'(\rh)\partial_x^jn]H'(\rh)\partial_x^jn,&\quad j=1,2.\end{aligned}
\]
For the viscosity coefficient perturbation, use
\[
\begin{aligned}\|\rho^{-1}-\rh^{-1}\|_{L^\infty}+\|\nabla(\rho^{-1}-\rh^{-1})\|_{L^4}+\|\nabla\partial_x(\rho^{-1}-\rh^{-1})\|_{L^2}\leq C\|n\|_{H^2}.\end{aligned}
\]
The viscosity coefficient perturbations at first and second order are, respectively,
\begin{align*}
&\partial_x\{(\rho^{-1}-\bar\rho^{-1})
[\mu\Delta+(\mu+\mu')\nabla\operatorname{div}]v\}\\
&=(\rho^{-1}-\bar\rho^{-1})
[\mu\Delta+(\mu+\mu')\nabla\operatorname{div}]\partial_xv
+\partial_x(\rho^{-1})[\mu\Delta+(\mu+\mu')\nabla\operatorname{div}]v,\end{align*}and\begin{align*}&
\partial_x^2\{(\rho^{-1}-\bar\rho^{-1})
[\mu\Delta+(\mu+\mu')\nabla\operatorname{div}]v\}\\
&=(\rho^{-1}-\bar\rho^{-1})
[\mu\Delta+(\mu+\mu')\nabla\operatorname{div}]\partial_x^2v\\
&\quad+2\partial_x(\rho^{-1})
[\mu\Delta+(\mu+\mu')\nabla\operatorname{div}]\partial_xv
+\partial_x^2(\rho^{-1})[\mu\Delta+(\mu+\mu')\nabla\operatorname{div}]v.
\end{align*}
Integrating by parts and using periodicity and the zero wall trace of the divergence inverse, we obtain\begin{equation}
\begin{aligned}
&\int_\Omega(\rho^{-1}-\rh^{-1})[\mu\Delta+(\mu+\mu')\nabla\operatorname{div}]\partial_x^jv\cdot\operatorname{div}^{-1}(H'(\rh)\partial_x^jn)\\& =-\mu\int_\Omega\nabla\partial_x^jv_1\cdot\nabla[(\rho^{-1}-\rh^{-1})\operatorname{div}^{-1}(H'(\rh)\partial_x^jn)_1]\\&\quad-\mu\int_\Omega\nabla\partial_x^jv_2\cdot\nabla[(\rho^{-1}-\rh^{-1})\operatorname{div}^{-1}(H'(\rh)\partial_x^jn)_2]\\&\quad-(\mu+\mu')\int_\Omega\operatorname{div}\partial_x^jv\left[\nabla(\rho^{-1}-\rh^{-1})\cdot\operatorname{div}^{-1}(H'(\rh)\partial_x^jn)\right.\\ &\left.\quad{}+(\rho^{-1}-\rh^{-1})H'(\rh)\partial_x^jn\right].\end{aligned}
\end{equation}
The remaining integrals satisfy
\begin{align*}
&\left|\int_\Omega(\rho^{-1}-\bar\rho^{-1})
[\mu\Delta+(\mu+\mu')\nabla\operatorname{div}]\partial_x^jv
\cdot\operatorname{div}^{-1}(H'(\bar\rho)\partial_x^jn)\right|\\
&\le C\|\nabla\partial_x^jv\|_{L^2}
\biggl[\|\rho^{-1}-\bar\rho^{-1}\|_{L^\infty}
\|\operatorname{div}^{-1}(H'(\bar\rho)\partial_x^jn)\|_{H^1}\\
&\quad{}+\|\nabla(\rho^{-1}-\bar\rho^{-1})\|_{L^4}
\|\operatorname{div}^{-1}(H'(\bar\rho)\partial_x^jn)\|_{L^4}\biggr]\\
&\le C\|n\|_{H^2}\|\nabla\partial_x^jv\|_{L^2}
\|\partial_x^jn\|_{L^2}.
\end{align*}
The coefficient derivative terms satisfy
\begin{align*}
&\left|\int_\Omega\partial_x(\rho^{-1})[\mu\Delta+(\mu+\mu')\nabla\operatorname{div}]\partial_x^{j-1}v\cdot\operatorname{div}^{-1}(H'(\rh)\partial_x^jn)\right|\\& \leq C\|n\|_{H^2}\|v\|_{H^3}\|\partial_x^jn\|_{L^2},\quad j=1,2,\end{align*}and\begin{align*}&
\left|\int_\Omega\partial_x^2(\rho^{-1})[\mu\Delta+(\mu+\mu')\nabla\operatorname{div}]v\cdot\operatorname{div}^{-1}(H'(\rh)\partial_x^2n)\right|\\& \leq C\|n\|_{H^2}\|v\|_{H^3}\|\partial_x^2n\|_{L^2}.    
\end{align*}
By \eqref{eq:fg-recovery} and Young's inequality,
all these terms are bounded by
\begin{equation}\label{eq:fg-horizontal-cross-nonlinear}
C\|(n,v)\|_{H^2}\sum_{i=0}^{3}D_i.
\end{equation}
Combining \eqref{eq:fg-horizontal-cross-linear} and
\eqref{eq:fg-horizontal-cross-nonlinear}, and applying
Young's inequality, we obtain
\begin{equation}\label{eq:fg-horizontal-cross}
\begin{aligned}
&\partial_t\left[-\int_\Omega\partial_x^jv\cdot
\operatorname{div}^{-1}(H'(\bar\rho)\partial_x^jn)\right]
+\displaystyle \frac1{2C^2}\|\partial_x^jn\|_{L^2}^2\\
& \le C\|\nabla\partial_x^jv\|_{L^2}^2
+C\|(n,v)\|_{H^2}\sum_{i=0}^{3}D_i,
\qquad j=1,2.
\end{aligned}
\end{equation}
Before fixing $C_4$, choose $C_3$ also to satisfy
\[
C_3\geq\max\{2,C\},\qquad
\frac{\xi C}{C_3^4}\leq\frac{\mu-\mu_*(\beta)}2.
\]
Here $C$ is the linear constant in \eqref{eq:fg-horizontal-cross} and is independent of $C_3,C_4$.
Multiplying \eqref{eq:fg-horizontal-cross} by $\xi/C_3^4$ and adding \eqref{eq:fg-horizontal-basic}, we choose $C_4\geq1$ sufficiently large so that the resulting dissipation controls both $\|\partial_x^jn\|_{L^2}^2$ and $\|\nabla\partial_x^jv\|_{L^2}^2$, while \eqref{eq:fg-normal-first}--\eqref{eq:fg-normal-second} also hold. In particular, we require $C_4\geq2C_3^6$ and $C_4\geq2\xi/(\mu-\mu_*(\beta))$.
\begin{equation}\label{eq:fg-horizontal}
\begin{aligned}
&\partial_t\left\{\displaystyle \frac12\int_\Omega[H'(\bar\rho)(\partial_x^jn)^2+\rho|\partial_x^jv|^2]
-\displaystyle \frac{\xi}{C_{3}^4}\int_\Omega\partial_x^jv\cdot\operatorname{div}^{-1}(H'(\bar\rho)\partial_x^jn)\right\}\\
&+\displaystyle \frac{\xi}{C_{4}}(\|\partial_x^jn\|_{L^2}^2+\|\nabla\partial_x^jv\|_{L^2}^2)
\le C\|(n,v)\|_{H^2}\sum_{i=0}^3D_i,\qquad j=1,2.
\end{aligned}
\end{equation}
Applying $\partial_t$ to \eqref{r:material} and expanding $F$ and $G$, we obtain
\[(\partial_t+y\partial_x+v\cdot\nabla)\partial_tn
+\rho\operatorname{div}\partial_tv+\partial_tv\cdot\nabla\rho
=-\partial_tn\operatorname{div}v,\]and\begin{align*}&(\partial_t+y\partial_x+v\cdot\nabla)\partial_tv
+((1-\beta)\partial_tv_2,\beta\partial_tv_1)
+\partial_tv\cdot\nabla v+\nabla(H'(\bar\rho)\partial_tn)\\
&=\rho^{-1}[\mu\Delta+(\mu+\mu')\nabla\operatorname{div}]\partial_tv
-\nabla\{[H'(\rho)-H'(\bar\rho)]\partial_tn\}
\\&\quad+\partial_t(\rho^{-1})[\mu\Delta+(\mu+\mu')\nabla\operatorname{div}]v.
\end{align*}
Multiply the two equations by \(H'(\bar\rho)\partial_tn\) and \(\rho\partial_tv\), respectively, to obtain
\[
\begin{aligned}\int_\Omega\rho\partial_tv\cdot(\partial_t+y\partial_x+v\cdot\nabla)\partial_tv=\frac12\frac{d}{dt}\int_\Omega\rho|\partial_tv|^2.\end{aligned}
\]and
\begin{align*}
&\int_\Omega H'(\bar\rho)\partial_tn
(\partial_t+y\partial_x+v\cdot\nabla)\partial_tn\\
& =\displaystyle \frac12\partial_t\int_\Omega H'(\bar\rho)(\partial_tn)^2
-\displaystyle \frac12\int_\Omega[H'(\bar\rho)\operatorname{div}v
+v_2\partial_yH'(\bar\rho)](\partial_tn)^2.
\end{align*}
The boundary integrals vanish by periodicity and \(v=\partial_tv=0\) at the walls. The leading pressure terms satisfy
\begin{align*}
&\int_\Omega H'(\bar\rho)\partial_tn
[\rho\operatorname{div}\partial_tv+\partial_tv\cdot\nabla\rho]
+\int_\Omega\rho\partial_tv\cdot\nabla(H'(\bar\rho)\partial_tn)=0.
\end{align*}
The density transport terms and the velocity convection term satisfy\[
\begin{aligned}
&\left|\frac12\int_\Omega[H'(\rh)\operatorname{div}v+v_2\partial_yH'(\rh)](\partial_tn)^2\right|+\left|\int_\Omega H'(\rh)(\partial_tn)^2\operatorname{div}v\right|\\& \leq C\|v\|_{H^3}\|\partial_tn\|_{L^2}^2\leq C\|(n,v)\|_{H^2}(\|n\|_{H^2}^2+\|v\|_{H^3}^2),\end{aligned}\]and
\[\left|\int_\Omega\rho\partial_tv\cdot(\partial_tv\cdot\nabla v)\right|\leq C\|v\|_{H^2}\|\partial_tv\|_{H^1}^2.\]
The pressure remainder after time differentiation is
\[-\int_\Omega\rho\partial_tv\cdot
\nabla\{[H'(\rho)-H'(\bar\rho)]\partial_tn\}=\int_\Omega[H'(\rho)-H'(\bar\rho)]\partial_tn\,
\operatorname{div}(\rho\partial_tv),\]
Using\[
\begin{aligned}\|\operatorname{div}(\rho\partial_tv)\|_{L^2}\leq C\|\partial_tv\|_{H^1},\end{aligned}
\]we obtain\[
\begin{aligned}
&\left|\int_\Omega[H'(\rho)-H'(\rh)]\partial_tn\operatorname{div}(\rho\partial_tv)\right|\\ &\leq C\|n\|_{H^2}\|\partial_tn\|_{L^2}\|\partial_tv\|_{H^1} \leq C\|(n,v)\|_{H^2}\sum_{i=0}^3D_i.\end{aligned}
\]
By \eqref{r:nt}, \eqref{eq:fg-recovery}, and $\partial_t(\rho^{-1})=-\rho^{-2}\partial_tn$, we obtain
\[
\begin{aligned}
&\left|\int_\Omega\rho\partial_tv\cdot\{\partial_t(\rho^{-1})[\mu\Delta+(\mu+\mu')\nabla\operatorname{div}]v\}\right|\\ &\leq C\|\partial_tn\|_{L^2}\|v\|_{H^3}\|\partial_tv\|_{H^1} \leq C\|(n,v)\|_{H^2}\sum_{i=0}^3D_i.\end{aligned}
\]
By \eqref{r:signed-coercive} and \(D_2=\|\nabla\partial_tv\|_{L^2}^2\),
\[
\begin{aligned}
&\mu\|\nabla\partial_tv\|_{L^2}^2
+(\mu+\mu')\|\operatorname{div}\partial_tv\|_{L^2}^2
+\int_\Omega\bar\rho\,\partial_tv_1\,\partial_tv_2\\
&\ge(\mu-\mu_{\ast}(\beta))D_2
+(\mu+\mu')\|\operatorname{div}\partial_tv\|_{L^2}^2
\ge\xi D_2.
\end{aligned}
\]Moreover,
 \[
\left|\int_\Omega n\,\partial_tv_1\partial_tv_2\right|
 \le C\|n\|_{H^2}\|\partial_tv\|_{L^2}^2
 \le C\|(n,v)\|_{H^2}\sum_{i=0}^3D_i.
\]
Combining the remainder estimates and using \(\partial_tv|_{y=\pm L}=0\) gives
\begin{equation}\label{eq:fg-time-est}
\partial_tE_2+\displaystyle \frac{\xi}{C_{4}}D_2
\le C\|(n,v)\|_{H^2}\sum_{i=0}^3D_i.
\end{equation}

It remains to control the vertical derivatives of the density.
Applying $\partial_y$ to 
 \eqref{r:material}$_1$ and expanding $F=-\operatorname{div}(nv)$,
we obtain
\begin{equation}\label{eq:fg-normal-continuity}
\begin{aligned}
(\partial_t+y\partial_x+v\cdot\nabla)\partial_yn
+\rho\partial_y\operatorname{div}v&=-(\bar\rho'+\partial_yn)(\operatorname{div}v+\partial_yv_2)
\\&\quad-(1+\partial_yv_1)\partial_xn-\bar\rho''v_2.
\end{aligned}
\end{equation}
Taking the vertical component of \eqref{r:material}$_2$,
substituting the expression for $G_2$, and multiplying
by $\rho$, we obtain\begin{equation}\label{eq:fg-normal-momentum}
\begin{aligned}
(2\mu+\mu')\partial_y\operatorname{div}v
{}&=\rho(\partial_tv_2+y\partial_xv_2+v\cdot\nabla v_2+\beta v_1)
+\rho H'(\rho)\partial_yn\\
&\quad+\rho[H'(\rho)-H'(\bar\rho)]\bar\rho'
-\mu(\partial_x^2v_2-\partial_x\partial_yv_1).
\end{aligned}\end{equation}
Substituting \eqref{eq:fg-normal-momentum} into
\eqref{eq:fg-normal-continuity} and using
$\rho^2H'(\rho)=\gamma\rho^\gamma$, we obtain 
\begin{equation}\label{eq:fg-normal-base}
\begin{aligned}
&(\partial_t+y\partial_x+v\cdot\nabla)\partial_yn
+\displaystyle \frac{\gamma\rho^\gamma}{2\mu+\mu'}\partial_yn\\
&=-\displaystyle \frac{\rho^2}{2\mu+\mu'}(\partial_tv_2+y\partial_xv_2+v\cdot\nabla v_2+\beta v_1)-(1+\partial_yv_1)\partial_xn-(\partial_y^2\bar\rho)v_2
\\
&\quad-\displaystyle \frac{\rho^2[H'(\rho)-H'(\bar\rho)]}{2\mu+\mu'}\partial_y\bar\rho
-(\partial_y\bar\rho+\partial_yn)(\operatorname{div}v+\partial_yv_2)\\&\quad+\displaystyle \frac{\mu\rho}{2\mu+\mu'}(\partial_x^2v_2-\partial_x\partial_yv_1).
\end{aligned}
\end{equation}
Since $\rho\ge \frac12\min_{[-L,L]}\bar\rho>0$
and $2\mu+\mu'>0$, applying \(\partial_x\) and \(\partial_y\) to
\eqref{eq:fg-normal-base}, we use
\[
[\partial_x,\partial_t+y\partial_x+v\cdot\nabla]\partial_y n
 =\partial_xv\cdot\nabla\partial_y n,
\]and
\[
[\partial_y,\partial_t+y\partial_x+v\cdot\nabla]\partial_y n
 =\partial_x\partial_y n
  +\partial_yv\cdot\nabla\partial_y n,
\]
and for \(k=x,y\),
\[
\partial_k\{\rho^2[H'(\rho)-H'(\bar\rho)]\}
 =2\rho\,\partial_k\rho[H'(\rho)-H'(\bar\rho)]
 +\rho^2[H''(\rho)\partial_k\rho
        -H''(\bar\rho)\partial_k\bar\rho].
\]
The nonlinear parts of the transport commutators satisfy
\[
\|\partial_kv\cdot\nabla\partial_yn\|_{L^2}
\le\|\partial_kv\|_{L^\infty}\|\nabla\partial_yn\|_{L^2}
\le C\|v\|_{H^3}\|n\|_{H^2},\qquad k=x,y.
\]
Taylor's formula gives
\[
\rho^2=\bar\rho^2+n(\rho+\bar\rho),
\qquad
\rho^2[H'(\rho)-H'(\bar\rho)]
 =\bar\rho^2H''(\bar\rho)n
  +O(n^2).
\]
Taylor's formula and product estimates give\[
\begin{cases}\|\rho^2[H'(\rho)-H'(\rh)]-\rh^2H''(\rh)n\|_{H^1}\leq C\|n\|_{H^2}\|n\|_{H^1},\\ \|n(\rho+\rh)(y\partial_xv_2+\beta v_1)\|_{H^1}\leq C\|n\|_{H^2}\|v\|_{H^2},\\ \|\rho^2(v\cdot\nabla v_2)\|_{H^1}\leq C\|v\|_{H^2}^2,\\ \|\partial_yn(\operatorname{div}v+\partial_yv_2)\|_{H^1}+\|\partial_yv_1\partial_xn\|_{H^1}\leq C\|n\|_{H^2}\|v\|_{H^3},\\ \|n(\partial_x^2v_2-\partial_x\partial_yv_1)\|_{H^1}\leq C\|n\|_{H^2}\|v\|_{H^3},\\ \|n(\rho+\rh)\partial_tv\|_{H^1}\leq C\|n\|_{H^2}\|\partial_tv\|_{H^1}.\end{cases}
\]

Applying $\partial_y$ to \eqref{eq:fg-normal-base} introduces $\partial_x\partial_y^2v_1$. Expanding the horizontal component of \eqref{r:material}$_2$, multiplying by $\rho$, and applying $\partial_x$, we obtain
\begin{align*}
\mu\partial_x\partial_y^2v_1
={}&\partial_x\{\rho(\partial_tv_1+y\partial_xv_1+v\cdot\nabla v_1+(1-\beta)v_2)\}
+\partial_x(\gamma\rho^{\gamma-1}\partial_xn)\\
&-(2\mu+\mu')\partial_x^3v_1-(\mu+\mu')\partial_x^2\partial_yv_2.
\end{align*}
The pressure contribution satisfies
\begin{align*}
\partial_x(\gamma\rho^{\gamma-1}\partial_xn)
&=\gamma\rho^{\gamma-1}\partial_x^2n
+\gamma(\gamma-1)\rho^{\gamma-2}(\partial_xn)^2.
\end{align*}So we obtain
\[
\begin{aligned}\|\partial_x(\gamma\rho^{\gamma-1}\partial_xn)\|_{L^2}&\leq C\|\partial_x^2n\|_{L^2}+C\|n\|_{H^2}\|n\|_{H^1},\end{aligned}
\]and
\[
\|\partial_x(\rho\partial_tv_1)\|_{L^2}\leq C\|\partial_tv\|_{H^1},\qquad \|\partial_x(\rho v\cdot\nabla v_1)\|_{L^2}\leq C\|v\|_{H^2}^2.
\]
Therefore,
\begin{equation}\label{eq:fg-mixed-recovery}
\begin{aligned}
\|\partial_x\partial_y^2v_1\|_{L^2}
\le C(&\|\partial_tv\|_{H^1}+\|\nabla\partial_x^2v\|_{L^2}
+\|\partial_x^2n\|_{L^2}+\|v\|_{H^2}+\|n\|_{H^1}).
\end{aligned}
\end{equation}
Using the bounded background coefficients and the Poincar\'e inequality, the linear terms on the right-hand sides of \eqref{eq:fg-normal-base} and its $x$- and $y$-derivatives are bounded by\[\begin{cases}
C(\|n\|_{L^2}+\|\nabla v\|_{L^2}+\|\partial_tv\|_{L^2}+\|\partial_xn\|_{L^2}+\|\nabla\partial_xv\|_{L^2}),\\ C(\|\partial_tv\|_{H^1}+\|v\|_{H^2}+\|\partial_xn\|_{L^2}+\|\partial_x^2n\|_{L^2}+\|\nabla\partial_x^2v\|_{L^2}),\\ C(\|\partial_tv\|_{H^1}+\|v\|_{H^2}+\|n\|_{H^1}+\|\partial_x^2n\|_{L^2}+\|\nabla\partial_x^2v\|_{L^2}+\|\partial_x\partial_yn\|_{L^2}).\end{cases}\]
For the $y$-derivative, \eqref{eq:fg-mixed-recovery} controls $\partial_x\partial_y^2v_1$.
The terms from differentiating the background coefficients satisfy the following estimates, with $C$ allowed to depend on $\varepsilon$:\[
\left|\int_\Omega\frac{\gamma^2\rh^{\gamma-1}\rh'}{2\mu+\mu'}\partial_yn\partial_y^2n\right|\leq\varepsilon\|\partial_y^2n\|_{L^2}^2+C\|\partial_yn\|_{L^2}^2,\]and\[\left|\int_\Omega\frac{2\rh\rh'}{2\mu+\mu'}\partial_tv_2\partial_y^2n\right|\leq\varepsilon\|\partial_y^2n\|_{L^2}^2+C\|\partial_tv\|_{L^2}^2.
\]
We also have
\[
\|\rho^\gamma-\rh^\gamma\|_{L^\infty}\leq C\|n\|_{H^2},\qquad \|\nabla(\rho^\gamma-\rh^\gamma)\|_{L^4}\leq C\|n\|_{H^2}, \]and\[\|\rho^{\gamma-1}\partial_y\rho-\rh^{\gamma-1}\rh'\|_{L^4}\leq C\|n\|_{H^2}.
\]
Pairing the nonlinear terms with the corresponding density derivatives and using the preceding product estimates, we obtain
\begin{align*}
&C\|n\|_{H^2}
\bigl[\|n\|_{H^2}^2+\|v\|_{H^3}^2+\|\partial_tv\|_{H^1}^2\bigr]
+C\|v\|_{H^3}\|n\|_{H^2}^2\le C\|(n,v)\|_{H^2}\sum_{i=0}^3D_i.
\end{align*}
Testing \eqref{eq:fg-normal-base} and its $x$- and $y$-derivatives with \(\partial_yn\), \(\partial_x\partial_yn\), and \(\partial_y^2n\), respectively, and integrating, the boundary terms vanish by horizontal periodicity and the no-slip condition.
\begin{align*}
&\int_\Omega\partial_yn(\partial_t+y\partial_x+v\cdot\nabla)\partial_yn=\displaystyle \frac12\partial_t\|\partial_yn\|_{L^2}^2
-\displaystyle \frac12\int_\Omega(\operatorname{div}v)(\partial_yn)^2
\end{align*}
The damping lower bound, Young's inequality, and \eqref{eq:fg-recovery} give
\begin{equation}\label{eq:fg-normal-first}
\begin{aligned}
\partial_t\|\partial_yn\|_{L^2}^2+\displaystyle \frac1{C_{4}}\|\partial_yn\|_{L^2}^2&\le C_{4}(D_0+D_2+\|\partial_xn\|_{L^2}^2+\|\nabla\partial_xv\|_{L^2}^2)
\\&\quad+C\|(n,v)\|_{H^2}\sum_{i=0}^3D_i.
\end{aligned}
\end{equation}and
\begin{equation}\label{eq:fg-normal-mixed}
\begin{aligned}
\partial_t\|\partial_x\partial_yn\|_{L^2}^2+\displaystyle \frac1{C_{4}}\|\partial_x\partial_yn\|_{L^2}^2
&\le C_{4}(D_0+D_2+\|\partial_xn\|_{L^2}^2+\|\nabla\partial_xv\|_{L^2}^2+\|\partial_yn\|_{L^2}^2\\
&\quad+\|\partial_x^2n\|_{L^2}^2+\|\nabla\partial_x^2v\|_{L^2}^2)+C\|(n,v)\|_{H^2}\sum_{i=0}^3D_i.
\end{aligned}
\end{equation}and
\begin{equation}\label{eq:fg-normal-second}
\begin{aligned}
\partial_t\|\partial_y^2n\|_{L^2}^2+\displaystyle \frac1{C_{4}}\|\partial_y^2n\|_{L^2}^2&\le C_{4}(D_0+D_2+\|\partial_xn\|_{L^2}^2+\|\nabla\partial_xv\|_{L^2}^2
+\|\partial_x^2n\|_{L^2}^2\\
&\quad+\|\partial_yn\|_{L^2}^2+\|\nabla\partial_x^2v\|_{L^2}^2+\|\partial_x\partial_yn\|_{L^2}^2)
\\&\quad+C\|(n,v)\|_{H^2}\sum_{i=0}^3D_i.
\end{aligned}
\end{equation}

Multiplying \eqref{eq:fg-normal-first} by $\xi/(4C_4^2)$ and adding the $j=1$ inequality in \eqref{eq:fg-horizontal}, we obtain
\begin{equation}\label{eq:fg-first-est}
\partial_tE_1+\displaystyle \frac\xi{2C_{4}}D_1
\le\displaystyle \frac\xi{4C_{4}}(D_0+D_2)
+C\|(n,v)\|_{H^2}\sum_{i=0}^3D_i.
\end{equation}
Similarly, multiply \eqref{eq:fg-normal-mixed} and
\eqref{eq:fg-normal-second} by $\xi/(8C_4^2)$ and
$\xi/(64C_4^4)$, respectively, and add them to the
$j=2$ inequality in \eqref{eq:fg-horizontal}.
Using
\[
\|\partial_xn\|_{L^2}^2+\|\nabla\partial_xv\|_{L^2}^2+\|\partial_yn\|_{L^2}^2
\le4C_{4}^2D_1,
\]
we obtain
\begin{equation}\label{eq:fg-second-est}
\begin{aligned}
\partial_tE_3+\displaystyle \frac\xi{2C_{4}}D_3
\le{}&\left(\displaystyle \frac\xi{8C_{4}}+\displaystyle \frac\xi{64C_{4}^3}\right)(D_0+4C_{4}^2D_1+D_2)+C\|(n,v)\|_{H^2}\sum_{i=0}^3D_i.
\end{aligned}
\end{equation}
Combining \eqref{r:E0}, \eqref{eq:fg-time-est}, \eqref{eq:fg-first-est}, and \eqref{eq:fg-second-est}, we choose $C_5\ge2C_4$ sufficiently large to obtain
\begin{equation}\label{eq:fg-final}
\begin{cases}
\partial_t\widetilde E+\displaystyle \frac\xi{C_{5}}D_0
\le C_{5}\|(n,v)\|_{H^2}\sum_{j=0}^3D_j,\\
\partial_t E_2+\displaystyle \frac\xi{C_{5}}D_2
\le C_{5}\|(n,v)\|_{H^2}\sum_{j=0}^3D_j,\\
\partial_tE_1+\displaystyle \frac\xi{C_{5}}D_1
\le C_{5}\xi(D_0+D_2)+C_{5}\|(n,v)\|_{H^2}\sum_{j=0}^3D_j,\\
\partial_tE_3+\displaystyle \frac\xi{C_{5}}D_3
\le C_{5}\xi(D_0+D_1+D_2)+C_{5}\|(n,v)\|_{H^2}\sum_{j=0}^3D_j.
\end{cases}
\end{equation}

\section{Closure of the nonlinear energy estimate and exponential decay}\label{r:closure-section}

With $C_5$ fixed as above, define 
\begin{equation}\label{r:total-energy-M}
M:=(1+C_{5}^2)^2(\widetilde E+E_2)+(1+C_{5}^2)E_1+E_3.
\end{equation} Adding the four inequalities in \eqref{eq:fg-final}
with the weights in \eqref{r:total-energy-M}, we obtain
\begin{equation}\label{r:weighted}
\begin{aligned}
&\displaystyle \frac{\mathrm d}{\mathrm dt}M
+\displaystyle \frac{\xi}{C_{5}}\sum_{i=0}^3D_i\le
C_{5}(4+5C_{5}^2+2C_{5}^4)
\|(n,v)\|_{H^2}\sum_{i=0}^3D_i.
\end{aligned}
\end{equation}
Fix $C_3,C_4,C_5$. Enlarge $C_6$, if necessary,
so that the density lower bound and all smallness
requirements in Section~\ref{r:nonlinear-zero-section}
hold and $C_6\ge8C_3^7$. We also require\[
\begin{aligned}\frac{C_5(4+5C_5^2+2C_5^4)}{C_6}\leq\frac1{2C_5}.\end{aligned}
\]When $\|(n,v)\|_{H^2}\leq\xi/C_6$,
\begin{equation}\label{r:total}
\begin{aligned}
&\displaystyle \frac{\mathrm d}{\mathrm dt}M
+\displaystyle \frac{\xi}{2C_{5}}\sum_{i=0}^3D_i\le0.
\end{aligned}
\end{equation}
The energy definitions and cross-term estimates in Section~\ref{r:section-7} give
\[
\begin{aligned}
&\xi\|n\|_{H^2}^2+\|v\|_{L^2}^2
+\|\partial_tv\|_{L^2}^2\le CM.
\end{aligned}
\]
By \eqref{r:elliptic},
\[
\|v\|_{H^2}^2\le C\bigl(\|\partial_tv\|_{L^2}^2+\|n\|_{H^1}^2+\|v\|_{H^1}^2\bigr).
\]
Choose $\varepsilon>0$ such that $C\varepsilon\le\frac12$. By interpolation,
\[
\|v\|_{H^1}^2\le\varepsilon\|v\|_{H^2}^2+C_\varepsilon\|v\|_{L^2}^2.
\]
Absorbing the \(H^2\) term gives
\[
\|v\|_{H^2}^2
\le C\left(
\|\partial_tv\|_{L^2}^2+\|n\|_{H^1}^2+\|v\|_{L^2}^2
\right).
\]
Using \eqref{r:nt} and \eqref{eq:fg-recovery}, choose \(C_7\ge1\) sufficiently large to control the energy comparisons and the initial energy. We also require
$\widetilde E\le C_7D_0/(4C_3^6)$.
Then
\begin{equation}\label{r:equivalence}
C_{7}^{-1}\xi\|(n,v)\|_{H^2}^2
\le M\le C_{7}\|(n,v)\|_{H^2}^2.\end{equation}Moreover,
\[
\|n\|_{H^2}^2+\|v\|_{H^3}^2+\|\partial_tv\|_{H^1}^2
\le C_{7}\sum_{i=0}^3D_i,\qquad
M
\le C_{7}\sum_{i=0}^3D_i.
\]
The initial time derivative estimate \eqref{r:initial-derivatives} gives
\begin{equation}\label{r:initial-energy-four}
\begin{aligned}
&M(0)\le C_{7}\|(n,v)(0)\|_{H^2}^2.
\end{aligned}
\end{equation}
Integrating \eqref{r:total} gives
\begin{equation}\label{r:integrated-energy}
\begin{aligned}
&M(t)+\displaystyle \frac{\xi}{2C_{5}}
\int_0^t\sum_{i=0}^3D_i(s)\,\mathrm ds
\le C_{7}\|(n,v)(0)\|_{H^2}^2.
\end{aligned}
\end{equation}
By \eqref{r:integrated-energy} and \eqref{eq:fg-recovery}, we obtain the time-integrated estimate in \eqref{r:time-integrated-bound}.
Moreover, \eqref{r:total} and \(\displaystyle M\le C_7\sum_{i=0}^3D_i\) imply
\[
\begin{aligned}
&\displaystyle \frac{\mathrm d}{\mathrm dt}M+\displaystyle \frac{\xi}{2C_{5}C_{7}}
M\le0.
\end{aligned}
\]
By \eqref{r:E0} and the bound $\displaystyle\widetilde E\leq \frac{C_7D_0}{4C_3^6}$, we obtain
\[
E(t)\le3e^{-\displaystyle \tfrac{\xi t}{C_{7}}}E(0).
\]
Choose \(C_8\ge\max\{3,2C_5C_7^2\}\), depending only on the fixed parameters, and take
\[
0<\alpha\le\displaystyle \frac{\xi}{C_{8}}.
\]
The resulting estimates are
\begin{equation}\label{r:decay-four}
\|(n,v)(t)\|_{H^2}^2
\le C_{8}\xi^{-1}e^{-\alpha t}
\|(n,v)(0)\|_{H^2}^2,\qquad
E(t)\le3e^{-\alpha t}E(0),\end{equation}and
\begin{equation}\label{r:time-integrated-bound}
\int_0^t
\left(
\|n\|_{H^2}^2+\|v\|_{H^3}^2
+\|\partial_tv\|_{H^1}^2
\right)\,\mathrm ds
\le C_8\xi^{-1}\|(n,v)(0)\|_{H^2}^2.
\end{equation}
Using the a priori estimates established above, we extend
local strong solutions to global ones. Local strong solutions are constructed by the $s=2$ transport--parabolic iteration of Kagei and Kawashima \cite[Theorem 2.4 and Section 5]{KageiKawashima2006}. The transport velocity is tangent to the walls. For $s=2$, the required compatibility order is zero, so the compatibility condition is \(v_{\mathrm{in}}|_{y=\pm L}=0\).
After multiplication by $\rho$, \eqref{r:material}$_2$ has time
coefficient \(\rho I\) and Dirichlet form bounded below by
\(\mu\|\nabla v\|_{L^2}^2\) for \(\mu+\mu'\ge0\).

On $\mathbb T\times[-L,L]$, solve the transport step along characteristics and the parabolic step using horizontal Fourier modes and wall Dirichlet Galerkin functions. Horizontal difference quotients preserve periodicity and the wall trace, while the normal derivatives are recovered using
the elliptic estimates in \eqref{r:elliptic}. Thus the spatial estimates apply in the periodic spaces without additional boundary conditions in $x$.
Evaluating \eqref{r:material}$_2$ at $t=0$ gives $\partial_tv(0)\in L^2$.
The zero wall trace of \(\partial_t v\) is used only for almost every
positive time, through \(\partial_t v\in L^2(0,T;H_0^1)\).

Choose \(\delta_0>0\) small enough that \(\|(n_{\mathrm{in}},v_{\mathrm{in}})\|_{H^2}\le\delta_0\) implies \(\displaystyle \bar\rho+n_{\mathrm{in}}\ge\tfrac34\displaystyle \min_ {[-L,L]}\bar\rho\).

The local iteration yields a uniform existence time $T_0$, a uniform $H^2$ bound, and a unique strong solution with the regularity stated in Theorem~\ref{r:global}. \eqref{r:nt} gives a uniform $H^1$ bound for $\partial_tn$; interpolation and Sobolev embedding then yield
\[
\|n(t)-n_{\mathrm{in}}\|_{L^\infty}\le Ct^{\frac12},\qquad 0\le t\le T_0.
\]
Shortening \(T_0\) if necessary gives
\[
\rho\ge\displaystyle\frac12\displaystyle \min_ {[-L,L]}\bar\rho,\qquad
\int_\Omega n(t)\,\mathrm dx=\int_\Omega n_{\mathrm{in}}\,\mathrm dx=0,
\]
where the second identity follows from conservation of mass.
Evaluating \eqref{r:nt} at $t=0$ gives
\begin{equation}\label{r:initial-derivatives}
\|n_t(0)\|_{H^1}+\|v_t(0)\|_{L^2}
\le C\|(n_{\mathrm{in}},v_{\mathrm{in}})\|_{H^2}.
\end{equation}

Since \(v\in L^2(0,T;H^3)\),
\[
(y,0)+v\in L^1(0,T;W^{1,\infty}).
\]
Integration along the transport characteristics controls the second derivatives of the density in $L^2$. For the velocity,
\[
\partial_x^2v\in L^2(0,T;H_0^1),\qquad
\partial_t\partial_x^2v\in L^2(0,T;H^{-1}).
\]
By \eqref{r:material}$_1$, in the duality pairing between \(H^{-1}\) and \(H_0^1\),
\[
\left\langle
\bigl(\partial_t+((y,0)+v)\cdot\nabla\bigr)\partial_x^2v,\,
\rho\,\partial_x^2v
\right\rangle
=
\displaystyle \frac12\displaystyle \frac{\mathrm d}{\mathrm dt}
\int_\Omega\rho|\partial_x^2v|^2\,\mathrm dx.
\]The identity follows by regularization and \eqref{r:material}$_1$. Standard transport estimates, using
$v\in L^2(0,T;H^3)$, also yield
$n\in C([0,T];H^2)$.
Fix \(\delta_0,T_0\) and choose \(C_{10}\ge1\) so that
\[
C_{10}^{-1}\le\delta_0,\qquad
\sqrt{C_{8}}\,\xi^{-\displaystyle \tfrac{1}{2}}C_{10}^{-1}
\le\min\left\{\displaystyle \frac{\xi}{2C_{6}},\displaystyle \frac{\delta_0}{2}\right\}.
\]
Suppose \(\|(n_{\mathrm{in}},v_{\mathrm{in}})\|_{H^2}\le C_{10}^{-1}\), and let \(T_{\max}\) be the maximal existence time. The energy estimate and continuity in time give
\[
\sup_{0\le t<T_{\max}}\|(n,v)(t)\|_{H^2}
\le\sqrt{C_{8}}\,\xi^{-\displaystyle \tfrac{1}{2}}\|(n_{\mathrm{in}},v_{\mathrm{in}})\|_{H^2}
\le\min \left\{\displaystyle \frac{\xi}{2C_{6}},\displaystyle \frac{\delta_0}{2}\right\}.
\]
If \(T_{\max}<\infty\), choose \(t_0<T_{\max}\) with \(\displaystyle T_{\max}-t_0<\frac{T_0}{2}\). Then
\[
\|(n,v)(t_0)\|_{H^2}\le\displaystyle \frac{\delta_0}{2},
\qquad
t_0+T_0>T_{\max}.
\]
By uniqueness, the local solution starting at $t_0$ extends the original solution to $t_0+T_0>T_{\max}$, contradicting maximality. Hence $T_{\max}=\infty$, proving Theorem~\ref{r:global}.

\section{Improved stability condition}\label{r:section-10}

For the nonlinear estimates, work on an interval \([0,T]\) on which
\[
\sup_{0\le t\le T}\|(n,v)(t)\|_{H^2}
\le \min\{C_{14}^{-1},\delta_0\},
\]
where \(C_{14}\) is chosen below and \(\delta_0\) is as in Section~\ref{r:closure-section}. The constants in this section are chosen independently of \(\xi\).

Assume \eqref{r:split-parameters} throughout this section. 
Weighting the horizontal zero-mode velocity by \(\displaystyle\frac{\beta}{\beta-1}\) gives
\begin{equation}\label{eq:weighted-energy-identity}
\begin{aligned}
&\displaystyle \frac12\displaystyle \frac{d}{dt}\int_\Omega
\left[H'(\bar\rho)n^2+\bar\rho|v_{\ne}|^2
+\displaystyle \frac{\beta}{\beta-1}\bar\rho v_{1,0}^2
+\bar\rho v_{2,0}^2\right]+\displaystyle \frac{\mu\beta}{\beta-1}\|\partial_yv_{1,0}\|_{L^2}^2\\
&
+(2\mu+\mu')\|\partial_yv_{2,0}\|_{L^2}^2
+\mu\|\nabla v_{\ne}\|_{L^2}^2
+(\mu+\mu')\|\operatorname{div} v_{\ne}\|_{L^2}^2\\
&=-\int_\Omega\bar\rho v_{1,\ne}v_{2,\ne}
+\int_\Omega H'(\bar\rho)nF+\int_\Omega\bar\rho v_{\ne}\cdot G_{\ne}\\&\quad+\displaystyle \frac{\beta}{\beta-1}\int_\Omega\bar\rho v_{1,0}G_{1,0}
+\int_\Omega\bar\rho v_{2,0}G_{2,0}.
\end{aligned}
\end{equation}
The nonlinear estimates in Section~\ref{r:nonlinear-zero-section} give
\[
\begin{aligned}
&\left|\int_\Omega H'(\bar\rho)nF
+\int_\Omega\bar\rho v_{\ne}\cdot G_{\ne}
+\displaystyle \frac{\beta}{\beta-1}\int_\Omega\bar\rho v_{1,0}G_{1,0}
+\int_\Omega\bar\rho v_{2,0}G_{2,0}\right|\\
&\le C\|(n,v)\|_{H^2}
\bigl(\|n\|_{H^2}^2+\|v\|_{H^3}^2
+\|\partial_tv\|_{H^1}^2\bigr).
\end{aligned}
\]
Proposition~\ref{r:nonzero-shear} gives
\[
 \left|\int_\Omega\bar\rho v_{1,\ne}v_{2,\ne}\right|
 \le\mu_1(\beta)\|\nabla v_{\ne}\|_{L^2}^2.
\]
Thus the velocity dissipation controls \(\|\nabla v\|_{L^2}^2\) with coefficient
\(\min\{\displaystyle \frac{\mu\beta}{\beta-1},\,2\mu+\mu',\,\mu-\mu_1(\beta)\}>0\).

Adding \eqref{r:zero} and \eqref{eq:nonzero-compensation-nonlinear} gives
\[
\begin{aligned}
&\displaystyle \frac{d}{dt}\left[-\int_\Omega v_{2,0}(t,y)
 \int_{-L}^{y}n_0(t,s)\,ds
-\int_\Omega v_{\ne}\cdot\operatorname{div}^{-1}\bigl(H'(\bar\rho)n_{\ne}\bigr)\right]
+\displaystyle \frac1{C}\|n\|_{L^2}^2\\
&\le C\|\nabla v\|_{L^2}^2
+C\|(n,v)\|_{H^2}
 \bigl(\|n\|_{H^2}^2+\|v\|_{H^3}^2
      +\|\partial_tv\|_{H^1}^2\bigr).
\end{aligned}
\]
Choose $C_{11}\geq1$ sufficiently large to ensure positivity of the compensated energies and absorption of the velocity terms. We denote the resulting zeroth-order energy by
\[
\begin{aligned}
\mathcal E_0&=\displaystyle \frac12\int_\Omega\left[
 H'(\bar\rho)n^2+\bar\rho|v_{\ne}|^2
 +\displaystyle \frac{\beta}{\beta-1}\bar\rho v_{1,0}^2
 +\bar\rho v_{2,0}^2\right]\\
&\quad-\displaystyle \frac1{C_{11}^4}\int_\Omega v_{2,0}(t,y)
 \int_{-L}^{y}n_0(t,s)\,ds
-\displaystyle \frac1{C_{11}^4}\int_\Omega v_{\ne}\cdot
 \operatorname{div}^{-1}\bigl(H'(\bar\rho)n_{\ne}\bigr).
\end{aligned}
\]
Then
\[
 C^{-1}\|(n,v)\|_{L^2}^2\le\mathcal E_0
 \le C\|(n,v)\|_{L^2}^2.
\]

For $j=1,2$, apply $\partial_x^j$ to \eqref{r:material} and test with $H'(\bar\rho)\partial_x^jn$ and $\bar\rho\partial_x^jv$. By Proposition~\ref{r:nonzero-shear}, the differentiated velocities satisfy
\[
\mu\|\nabla\partial_x^jv\|_{L^2}^2+\int_\Omega\rh\partial_x^jv_1\partial_x^jv_2\geq(\mu-\mu_1(\beta))\|\nabla\partial_x^jv\|_{L^2}^2,\]and\[\left|\int_\Omega\rh\partial_tv_{1,\ne}\partial_tv_{2,\ne}\right|\leq\mu_1(\beta)\|\nabla\partial_tv_{\ne}\|_{L^2}^2.
\]
The remaining principal dissipation is bounded below by
\[
 \frac{\mu\beta}{\beta-1}\|\partial_y\partial_tv_{1,0}\|_{L^2}^2
 +(2\mu+\mu')\|\partial_y\partial_tv_{2,0}\|_{L^2}^2
 +(\mu-\mu_1(\beta))\|\nabla\partial_tv_{\ne}\|_{L^2}^2 .
\]
The first-order spatial energy is
\begin{align*}
\mathcal E_1&=\frac12\int_\Omega\left[
H'(\bar\rho)|\partial_xn|^2+\bar\rho|\partial_xv|^2\right]
-\frac1{C_{11}^4}\int_\Omega\partial_xv\cdot
\operatorname{div}^{-1}\bigl(H'(\bar\rho)\partial_xn\bigr)
\\&+\frac1{4C_{12}^2}\|\partial_yn\|_{L^2}^2.
\end{align*}
For the time derivatives, we define
\[
\mathcal E_2=\frac12\int_\Omega\biggl[
H'(\bar\rho)|\partial_tn|^2+\bar\rho|\partial_tv_{\ne}|^2
+\frac{\beta}{\beta-1}\bar\rho|\partial_tv_{1,0}|^2
+\bar\rho|\partial_tv_{2,0}|^2\biggr].
\]
The second-order spatial energy is
\begin{align*}
\mathcal E_3&=\frac12\int_\Omega\left[
H'(\bar\rho)|\partial_x^2n|^2+\bar\rho|\partial_x^2v|^2\right]
-\frac1{C_{11}^4}\int_\Omega\partial_x^2v\cdot
\operatorname{div}^{-1}\bigl(H'(\bar\rho)\partial_x^2n\bigr)
\\&+\frac1{8C_{12}^2}\|\partial_x\partial_yn\|_{L^2}^2
+\frac1{64C_{12}^4}\|\partial_y^2n\|_{L^2}^2.
\end{align*}
For \(j=1,2\), testing with the fixed background weights gives
\[
\begin{aligned}
&\int_\Omega H'(\bar\rho)\partial_x^j n
 (\partial_t+y\partial_x+v\cdot\nabla)\partial_x^j n+\int_\Omega\bar\rho\,\partial_x^j v\cdot
 (\partial_t+y\partial_x+v\cdot\nabla)\partial_x^j v\\
&=\frac12\frac{d}{dt}\int_\Omega
 \left[H'(\bar\rho)|\partial_x^j n|^2
       +\bar\rho|\partial_x^j v|^2\right]-\frac12\int_\Omega
 \operatorname{div}\bigl(H'(\bar\rho)v\bigr)
 |\partial_x^j n|^2
 \\&\quad-\frac12\int_\Omega
 \operatorname{div}(\bar\rho v)|\partial_x^j v|^2.
\end{aligned}
\]
The pressure pairing leaves
\[
\int_\Omega H'(\bar\rho)\partial_x^jn
 \operatorname{div}(n\partial_x^jv).
\]
Using
\[
\|H(\rho)-H(\bar\rho)-H'(\bar\rho)n\|_{H^2}
 \le C\|n\|_{H^2}^2,
\]
integration by parts and the estimates of Section~\ref{r:section-7} bound
the transport, convection, and pressure remainders by
\[
C\|(n,v)\|_{H^2}
 (\|n\|_{H^2}^2+\|v\|_{H^3}^2).
\]
Since
\[
\frac{\bar\rho}{\rho}-1=-\frac n\rho,
\qquad
\left\|\frac n\rho\right\|_{L^\infty}
 +\left\|\nabla\frac n\rho\right\|_{L^4}
 \le C\|n\|_{H^2},
\]
integration by parts gives, for \(j=1,2\),
\[
\begin{aligned}
&-\int_\Omega
 \bar\rho\rho^{-1}\partial_x^jv\cdot
 [\mu\Delta+(\mu+\mu')\nabla\operatorname{div}]
 \partial_x^jv\\
&\ge
 \mu\|\nabla\partial_x^jv\|_{L^2}^2
 +(\mu+\mu')\|\operatorname{div}\partial_x^jv\|_{L^2}^2
 -C\|n\|_{H^2}\|v\|_{H^3}^2.
\end{aligned}
\]
The viscosity coefficient commutators satisfy the same
remainder bound by the estimates of Section~\ref{r:section-7}.
Applying $\partial_t$ to \eqref{r:material}, we test with $H'(\bar\rho)\partial_tn$ and $\displaystyle\bar\rho\partial_tv+\frac{\bar\rho(\partial_tv_{1,0},0)}{\beta-1}$. The zero-mode shear--rotation terms cancel as in
\eqref{eq:weighted-energy-identity}. Since horizontal averaging commutes with $\partial_t$, we obtain
\[
\begin{aligned}
&\left\langle
  \bigl(\partial_t+y\partial_x+v\cdot\nabla\bigr)\partial_t v,\,
  \bar\rho\,\partial_t v+
  \displaystyle \frac{\bar\rho}{\beta-1}(\partial_t v_{1,0},0)
\right\rangle\\
&=
\displaystyle \frac12\displaystyle \frac{\mathrm d}{\mathrm dt}
\int_\Omega\bar\rho\left(
|\partial_t v|^2+\displaystyle \frac{|\partial_t v_{1,0}|^2}{\beta-1}\right)
-\displaystyle \frac12\int_\Omega\operatorname{div}(\bar\rho v)|\partial_t v|^2
\\&\quad+\displaystyle \frac1{\beta-1}\int_\Omega\bar\rho\,
(v\cdot\nabla\partial_t v_1)\partial_t v_{1,0}.
\end{aligned}
\]
The last term is bounded in absolute value by
$C\|v\|_{H^2}\|\partial_t v\|_{H^1}^2$.

The density transport and velocity convection terms are
estimated as in Section~\ref{r:section-7}. The pressure pairing leaves
\[
\int_\Omega H'(\bar\rho)\partial_tn\,
 \operatorname{div}(n\partial_tv),
\]
while the horizontal zero-mode correction has zero pairing
with every periodic pressure gradient. Integration by parts
in the pressure remainder gives
\[
\begin{aligned}
&\left|
 \int_\Omega\bar\rho\,\partial_tv\cdot
 \nabla\{[H'(\rho)-H'(\bar\rho)]\partial_tn\}
 \right|\le
 C\|n\|_{H^2}\|\partial_tn\|_{L^2}
 \|\partial_tv\|_{H^1}.
\end{aligned}
\]
Writing \(\displaystyle\frac{\bar\rho}{\rho}=1-\frac n\rho\), the constant-coefficient
part of the weighted viscous term gives
\[
\begin{aligned}
&\frac{\mu\beta}{\beta-1}
 \|\partial_y\partial_tv_{1,0}\|_{L^2}^2
 +(2\mu+\mu')
 \|\partial_y\partial_tv_{2,0}\|_{L^2}^2\\
&
 +\mu\|\nabla\partial_tv_{\ne}\|_{L^2}^2
 +(\mu+\mu')
 \|\operatorname{div}\partial_tv_{\ne}\|_{L^2}^2.
\end{aligned}
\]
For the coefficient perturbation, integration by parts and
\(H^1\hookrightarrow L^4\) give
\[
\begin{aligned}
&\left|
 \int_\Omega\frac n\rho
 \left[\partial_tv+
       \frac{(\partial_tv_{1,0},0)}{\beta-1}\right]
 \cdot[\mu\Delta+(\mu+\mu')\nabla\operatorname{div}]
 \partial_tv
 \right|\le C\|n\|_{H^2}\|\partial_tv\|_{H^1}^2.
\end{aligned}
\]
The remaining coefficient and pressure terms satisfy
\[
\begin{aligned}
&C\|\partial_tn\|_{L^2}\|v\|_{H^3}
 \|\partial_tv\|_{H^1}
 +C\|n\|_{H^2}\|\partial_tn\|_{L^2}
 \|\partial_tv\|_{H^1}\\
&\le
 C\|(n,v)\|_{H^2}
 (\|n\|_{H^2}^2+\|v\|_{H^3}^2
  +\|\partial_tv\|_{H^1}^2),
\end{aligned}
\]
where we used \eqref{r:nt}.
For horizontal density compensation, use $\operatorname{div}^{-1}(H'(\bar\rho)\partial_x^jn)$ as the test function, as in \eqref{eq:fg-horizontal-cross}. The pressure contribution is exactly
\[
-\int_\Omega\nabla(H'(\bar\rho)\partial_x^jn)\cdot
 \operatorname{div}^{-1}(H'(\bar\rho)\partial_x^jn)
=\|H'(\bar\rho)\partial_x^jn\|_{L^2}^2 .
\]
The source terms satisfy
\[
\begin{cases}
\|\operatorname{div}^{-1}(H'(\bar\rho)\partial_x^jF)\|_{L^2}
 \le C\|\partial_x^{j-1}(F-AF)\|_{L^2},\quad j=1,2,\\\displaystyle
\left|\int_\Omega \partial_x^jG\cdot
 \operatorname{div}^{-1}(H'(\bar\rho)\partial_x^jn)\right|
 \le C\|\partial_x^{j-1}G\|_{L^2}\|\partial_x^jn\|_{L^2},\quad j=1,2,\\
\|G\|_{H^1}
 \le C\|(n,v)\|_{H^2}(\|n\|_{H^2}+\|v\|_{H^3}).
\end{cases}
\]
The first source bound follows from \eqref{r:div-inverse-weight}, horizontal commutation of the divergence inverse, and \eqref{r:common-mass-commutators}, while the second follows by integration by parts in $x$. The remaining linear terms are bounded by $\varepsilon\|\partial_x^jn\|_{L^2}^2+C\|\nabla\partial_x^jv\|_{L^2}^2$. Choose $C_{11}$ sufficiently large so that the latter contribution, multiplied by $C_{11}^{-4}$, is at most $\displaystyle \frac{(\mu-\mu_1(\beta))\|\nabla\partial_x^jv\|_{L^2}^2}2$.
Adding the compensated estimate to the horizontal energy estimate and treating the time-derivative estimate separately, choose $C_{12}$ sufficiently large to obtain
\begin{equation}\label{r:split-horizontal-time-raw}
\begin{aligned}
&\displaystyle \frac{d}{dt}\left\{\displaystyle \frac12\int_\Omega
 [H'(\bar\rho)|\partial_x^jn|^2+\bar\rho|\partial_x^jv|^2]
 -\displaystyle \frac1{C_{11}^4}\int_\Omega\partial_x^jv\cdot\operatorname{div}^{-1}
 (H'(\bar\rho)\partial_x^jn)\right\}\\&+\displaystyle \frac1{C_{12}}(\|\partial_x^jn\|_{L^2}^2+
 \|\nabla\partial_x^jv\|_{L^2}^2)\le C\|(n,v)\|_{H^2}(\|n\|_{H^2}^2+\|v\|_{H^3}^2+
 \|\partial_tv\|_{H^1}^2),
\end{aligned}
\end{equation}and
\begin{equation}\label{eq:split-time-est}\displaystyle \frac{d}{dt}\mathcal E_2+\displaystyle \frac1{C_{12}}\|\nabla\partial_tv\|_{L^2}^2
 \le C\|(n,v)\|_{H^2}(\|n\|_{H^2}^2+\|v\|_{H^3}^2+
 \|\partial_tv\|_{H^1}^2).\end{equation}
The normal density estimates \eqref{eq:fg-normal-first}--\eqref{eq:fg-normal-second} apply with
\(C_4\) replaced by \(C_{12}\), since
\[
\rho\ge\frac12\min_{[-L,L]}\bar\rho>0,
\qquad
2\mu+\mu'\ge\mu>0.
\]
In these estimates, replace \(D_2\) by
\(\|\nabla\partial_tv\|_{L^2}^2\) and bound each nonlinear
remainder by
\[
C\|(n,v)\|_{H^2}
 (\|n\|_{H^2}^2+\|v\|_{H^3}^2
  +\|\partial_tv\|_{H^1}^2).
\]
The derivative \(\partial_x\partial_y^2v_1\) is controlled
by \eqref{eq:fg-mixed-recovery} and \eqref{r:elliptic}:
\[
\begin{aligned}
\|\partial_x\partial_y^2v_1\|_{L^2}
\le C(&\|\nabla\partial_tv\|_{L^2}
 +\|\nabla v\|_{L^2}
 +\|\nabla\partial_x^2v\|_{L^2}+\|n\|_{H^1}+\|\partial_x^2n\|_{L^2}).
\end{aligned}
\]
Substituting the $H^2$ estimate from \eqref{r:elliptic} into the $H^3$ estimate and applying Poincar\'e's inequality gives
\[
\|v\|_{H^3}^2\le C(\|\nabla\partial_tv\|_{L^2}^2+\|n\|_{H^2}^2+\|\nabla v\|_{L^2}^2).
\]
Choose \(C_{13}\ge1\) sufficiently large so that the following norm estimate and the four energy inequalities hold.
\begin{equation}\label{eq:split-norm-recovery}
\begin{aligned}
&\|n\|_{H^2}^2+\|v\|_{H^3}^2+\|\partial_tv\|_{H^1}^2\\
&\le C_{13}\biggl[
 \|n\|_{L^2}^2+\|\nabla v\|_{L^2}^2
 +\|\nabla\partial_tv\|_{L^2}^2
 +\|\partial_xn\|_{L^2}^2+\|\nabla\partial_xv\|_{L^2}^2
+\displaystyle \frac1{4C_{12}^2}\|\partial_yn\|_{L^2}^2\\
&\quad
 +\|\partial_x^2n\|_{L^2}^2
 +\|\nabla\partial_x^2v\|_{L^2}^2
 +\displaystyle \frac1{8C_{12}^2}\|\partial_x\partial_yn\|_{L^2}^2
 +\displaystyle \frac1{64C_{12}^4}\|\partial_y^2n\|_{L^2}^2\biggr].
\end{aligned}
\end{equation}
Add \eqref{eq:fg-normal-first}, \eqref{eq:fg-normal-mixed}, and \eqref{eq:fg-normal-second}, with $C_4$ replaced by $C_{12}$, to \eqref{r:split-horizontal-time-raw}, using the weights
\(1/(4C_{12}^2)\) for \(j=1\), and
\(1/(8C_{12}^2)\), \(1/(64C_{12}^4)\) for \(j=2\).
 The terms of the same order are absorbed into the dissipation.
For the lower-order terms, we use\[
\|\partial_xn\|_{L^2}^2+\|\nabla\partial_xv\|_{L^2}^2+\|\partial_yn\|_{L^2}^2
 \le 4C_{12}^2\left(\|\partial_xn\|_{L^2}^2+\|\nabla\partial_xv\|_{L^2}^2
 +\frac{\|\partial_yn\|_{L^2}^2}{4C_{12}^2}\right).
\]
Combining 
\eqref{r:zero}, \eqref{eq:nonzero-compensation-nonlinear},  \eqref{eq:fg-normal-first}--\eqref{eq:fg-normal-second}, \eqref{eq:weighted-energy-identity},
 \eqref{r:split-horizontal-time-raw} and
\eqref{eq:split-time-est}
 with the weights specified above and $C_4$ replaced by $C_{12}$, and enlarging $C_{13}$ after fixing $C_{12}$, we obtain the following four inequalities:
\[
\begin{aligned}
&\displaystyle \frac{d}{dt}\mathcal E_0
+\displaystyle \frac1{C_{13}}(\|n\|_{L^2}^2+\|\nabla v\|_{L^2}^2)
\le C_{13}\|(n,v)\|_{H^2}
 (\|n\|_{H^2}^2+\|v\|_{H^3}^2+\|\partial_tv\|_{H^1}^2),\\
&\displaystyle \frac{d}{dt}\mathcal E_2
+\displaystyle \frac1{C_{13}}\|\nabla\partial_tv\|_{L^2}^2
\le C_{13}\|(n,v)\|_{H^2}
 (\|n\|_{H^2}^2+\|v\|_{H^3}^2+\|\partial_tv\|_{H^1}^2),\\
&\displaystyle \frac{d}{dt}\mathcal E_1
+\displaystyle \frac1{C_{13}}\left(\|\partial_xn\|_{L^2}^2
 +\|\nabla\partial_xv\|_{L^2}^2
 +\displaystyle \frac1{4C_{12}^2}\|\partial_yn\|_{L^2}^2\right)\\
&\le C_{13}(\|n\|_{L^2}^2+\|\nabla v\|_{L^2}^2
 +\|\nabla\partial_tv\|_{L^2}^2)
 \\
&\quad+C_{13}\|(n,v)\|_{H^2}
 (\|n\|_{H^2}^2+\|v\|_{H^3}^2+\|\partial_tv\|_{H^1}^2),\\
&\displaystyle \frac{d}{dt}\mathcal E_3
+\displaystyle \frac1{C_{13}}\left(\|\partial_x^2n\|_{L^2}^2
 +\|\nabla\partial_x^2v\|_{L^2}^2\right.\left.
 +\displaystyle \frac1{8C_{12}^2}\|\partial_x\partial_yn\|_{L^2}^2
 +\displaystyle \frac1{64C_{12}^4}\|\partial_y^2n\|_{L^2}^2\right)\\
&\le C_{13}\|(n,v)\|_{H^2}(\|n\|_{H^2}^2+\|v\|_{H^3}^2+\|\partial_tv\|_{H^1}^2)+C_{13}(\|n\|_{L^2}^2+\|\nabla v\|_{L^2}^2
 \\
&\quad+\|\nabla\partial_tv\|_{L^2}^2)+C_{13}\left(\|\partial_xn\|_{L^2}^2
 +\|\nabla\partial_xv\|_{L^2}^2
 +\displaystyle \frac1{4C_{12}^2}\|\partial_yn\|_{L^2}^2\right).
\end{aligned}
\]

Combining the four energy inequalities with suitable weights, we define
\[
\widetilde M
=(1+C_{13}^2)^2(\mathcal E_0+\mathcal E_2)
 +(1+C_{13}^2)\mathcal E_1+\mathcal E_3.
\]
With $D_0$ and $D_2$ defined in Section~\ref{r:section-7}, set
\[
\widetilde D_0=D_0,\qquad \widetilde D_2=D_2,\qquad
\widetilde D_1
=\|\partial_x n\|_{L^2}^2+\|\nabla\partial_x v\|_{L^2}^2
  +\displaystyle \frac{1}{4C_{12}^2}\|\partial_y n\|_{L^2}^2,\]and\[
\widetilde D_3
=\|\partial_x^2 n\|_{L^2}^2+\|\nabla\partial_x^2 v\|_{L^2}^2
  +\displaystyle \frac{1}{8C_{12}^2}\|\partial_x\partial_y n\|_{L^2}^2
  +\displaystyle \frac{1}{64C_{12}^4}\|\partial_y^2 n\|_{L^2}^2.
\]
Adding the four energy inequalities with the weights
in the definition of $\widetilde M$, we obtain
\[
\begin{aligned}
&\displaystyle \frac{\mathrm d}{\mathrm dt}\widetilde M
 +\displaystyle \frac{1}{C_{13}}\sum_{i=0}^3\widetilde D_i \\&\le
 C_{13}(4+5C_{13}^2+2C_{13}^4)\|(n,v)\|_{H^2}
 \bigl(\|n\|_{H^2}^2+\|v\|_{H^3}^2+\|\partial_t v\|_{H^1}^2\bigr).
\end{aligned}
\]
Choose $C_{14}\geq1$ sufficiently large so that, whenever $\|(n,v)\|_{H^2}\leq C_{14}^{-1}$, \eqref{eq:split-norm-recovery} gives
\[
\begin{aligned}
&C_{13}(4+5C_{13}^2+2C_{13}^4)\|(n,v)\|_{H^2}
 \bigl(\|n\|_{H^2}^2+\|v\|_{H^3}^2+\|\partial_t v\|_{H^1}^2\bigr)\\
& \le
 \displaystyle \frac{\|n\|_{H^2}^2+\|v\|_{H^3}^2
 +\|\partial_t v\|_{H^1}^2}{2C_{13}^2} \le \displaystyle \frac{1}{2C_{13}}\sum_{i=0}^3\widetilde D_i.
\end{aligned}
\]
Therefore,
\[
\displaystyle \frac{\mathrm d}{\mathrm dt}\widetilde M
+\displaystyle \frac{1}{2C_{13}}\sum_{i=0}^3\widetilde D_i\le0.
\]
By the compensation and elliptic estimates, choose \(C_{15}\ge1\) so that
\[
C_{15}^{-1}\|(n,v)\|_{H^2}^2
\le\widetilde M\le C_{15}\|(n,v)\|_{H^2}^2,
\qquad
\widetilde M\le C_{15}\sum_{i=0}^3\widetilde D_i.
\]
It follows that
\[
\displaystyle \frac{\mathrm d}{\mathrm dt}\widetilde M
+\displaystyle \frac{1}{2C_{13}C_{15}}\widetilde M\le0.
\]
By the initial time-derivative estimate \eqref{r:initial-derivatives},
\[
\widetilde M(0)
\le C_{15}\|(n_{\mathrm{in}},v_{\mathrm{in}})\|_{H^2}^2.
\]
Therefore,
\[
\|(n,v)(t)\|_{H^2}^2
\le C_{15}^2 e^{-\frac{t}{2C_{13}C_{15}}}
\|(n_{\mathrm{in}},v_{\mathrm{in}})\|_{H^2}^2.
\]
The time-integrated estimate is
\[
\int_0^t
\bigl(\|n\|_{H^2}^2+\|v\|_{H^3}^2
+\|\partial_t v\|_{H^1}^2\bigr)\,\mathrm ds
\le 2C_{13}^2C_{15}
\|(n_{\mathrm{in}},v_{\mathrm{in}})\|_{H^2}^2.
\]
For the linear system,
\[
\displaystyle \frac{\mathrm d}{\mathrm dt}\mathcal E_0
+\displaystyle \frac{1}{C_{13}}
 \bigl(\|n\|_{L^2}^2+\|\nabla v\|_{L^2}^2\bigr)\le0.
\]
Poincar\'e's inequality and energy comparison give
\[
\mathcal E_0\le C_{15}\bigl(\|n\|_{L^2}^2+\|\nabla v\|_{L^2}^2\bigr),
\qquad
C_{15}^{-1}E\le\mathcal E_0\le C_{15}E.
\]
Choose \(C_{16}\) depending only on the fixed parameters and define \(\alpha\) by
\[
C_{16}\ge\max\{C_{15}^4,\,2C_{13}^2C_{15}\},
\qquad
\alpha=\displaystyle \frac{1}{C_{16}}>0.
\]
The decay \(\mathcal E_0(t)\le e^{\displaystyle \tfrac{-t}{C_{13}C_{15}}}\mathcal E_0(0)\) and the energy comparison give
\[
E(t)\le Ce^{-\alpha t}E(0).
\]
This proves Theorem~\ref{r:split-linear-main}.

Choose \(C_{17}\ge1\) sufficiently large so that
\[
\sqrt{C_{16}}\,C_{17}^{-1}
\le\min \left\{\displaystyle \frac{1}{2C_{14}},\displaystyle \frac{\delta_0}{2}\right\}.
\]
If \(\|(n_{\mathrm{in}},v_{\mathrm{in}})\|_{H^2}\le C_{17}^{-1}\),
then on the interval where the a priori assumption holds,
\[
\|(n,v)(t)\|_{H^2}
\le\sqrt{C_{16}}\,C_{17}^{-1}
\le\min \left\{\displaystyle \frac{1}{2C_{14}},
                \displaystyle \frac{\delta_0}{2}\right\}.
\]
By continuity, the a priori assumption holds throughout the maximal existence interval. The continuation argument in Section~\ref{r:closure-section} gives $T_{\max}=\infty$.
Hence
\[
\|(n,v)(t)\|_{H^2}^2
\le Ce^{-\alpha t}\|(n_{\mathrm{in}},v_{\mathrm{in}})\|_{H^2}^2,\]
\[
\int_0^\infty
 \bigl(\|n\|_{H^2}^2+\|v\|_{H^3}^2+\|\partial_t v\|_{H^1}^2\bigr)
 \,\mathrm dt
\le C\|(n_{\mathrm{in}},v_{\mathrm{in}})\|_{H^2}^2.
\]
This proves Theorem~\ref{r:split-main}.


\begingroup
\small
\begin{thebibliography}{99}


\bibitem{ADM2021}
P. Antonelli, M. Dolce and P. Marcati,
\textit{Linear stability analysis of the homogeneous Couette flow in a 2D isentropic compressible fluid},
Ann. PDE \textbf{7} (2021), no. 2, Paper No. 24, 53 pp.

\bibitem{AoyamaKagei2015}
R. Aoyama and Y. Kagei,
\textit{Large time behavior of solutions to the compressible Navier--Stokes equations around a parallel flow in a cylindrical domain},
Nonlinear Anal. \textbf{127} (2015), 362--396.
\href{https://doi.org/10.1016/j.na.2015.07.009}{doi:10.1016/j.na.2015.07.009}.

\bibitem{BGM2017}
J. Bedrossian, P. Germain and N. Masmoudi,
\textit{On the stability threshold for the 3D Couette flow in Sobolev regularity},
Ann. of Math. (2) \textbf{185} (2017), no. 2, 541--608.

\bibitem{BGM2019}
J. Bedrossian, P. Germain and N. Masmoudi,
\textit{Stability of the Couette flow at high Reynolds numbers in two dimensions and three dimensions},
Bull. Amer. Math. Soc. (N.S.) \textbf{56} (2019), no. 3, 373--414.

\bibitem{BMV2016}
J. Bedrossian, N. Masmoudi and V. Vicol,
\textit{Enhanced dissipation and inviscid damping in the inviscid limit of the Navier--Stokes equations near the two dimensional Couette flow},
Arch. Ration. Mech. Anal. \textbf{219} (2016), no. 3, 1087--1159.

\bibitem{CLWZ2020}
Q. Chen, T. Li, D. Wei and Z. Zhang,
\textit{Transition threshold for the 2-D Couette flow in a finite channel},
Arch. Ration. Mech. Anal. \textbf{238} (2020), no. 1, 125--183.

\bibitem{ChenWeiZhang2023}
Q. Chen, D. Wei and Z. Zhang,
\textit{Linear inviscid damping and enhanced dissipation for monotone shear flows},
Comm. Math. Phys. \textbf{400} (2023), 215--276.
\href{https://doi.org/10.1007/s00220-022-04597-2}{doi:10.1007/s00220-022-04597-2}.

\bibitem{ChenWeiZhang2024}
Q. Chen, D. Wei and Z. Zhang,
\textit{Transition threshold for the 3D Couette flow in a finite channel},
Mem. Amer. Math. Soc. \textbf{296} (2024), no. 1478.
\href{https://doi.org/10.1090/memo/1478}{doi:10.1090/memo/1478}.

\bibitem{ChenJu2025}
T. Chen and Q. Ju,
\textit{The global existence and low Mach number limit for full Navier--Stokes equations around the Couette flow in a finite channel},
Sci. China Math. \textbf{68} (2025), 1979--2002.

\bibitem{CDW2025}
M. Coti Zelati, A. Del Zotto and K. Widmayer,
\textit{On the stability of viscous three-dimensional rotating Couette flow},
\href{https://arxiv.org/abs/2501.17735v1}{arXiv:2501.17735v1} (2025).

\bibitem{EnomotoKagei2017}
S. Enomoto and Y. Kagei,
\textit{Asymptotic behavior of the linearized semigroup at space-periodic stationary solution of the compressible Navier--Stokes equation},
J. Math. Fluid Mech. \textbf{19} (2017), no. 4, 739--772.
\href{https://doi.org/10.1007/s00021-016-0304-3}{doi:10.1007/s00021-016-0304-3}.

\bibitem{HuangLiXu2026}
F. Huang, R. Li, and L. Xu,
\textit{Nonlinear stability threshold for compressible Couette flow},
Comm. Math. Phys. \textbf{407} (2026), no. 1, article 11,
\href{https://doi.org/10.1007/s00220-025-05519-8}{doi:10.1007/s00220-025-05519-8}.

\bibitem{HuangSunXuRotation2024}
W. Huang, Y. Sun, and X. Xu,
\textit{Stability of the Couette flow for 3D Navier--Stokes equations with rotation},
\href{https://arxiv.org/abs/2412.11005}{arXiv:2412.11005} (2024).

\bibitem{HuangSunXu2026}
W. Huang, Y. Sun and X. Xu,
\textit{On the Sobolev stability threshold for 3D Navier--Stokes equations with rotation near the Couette flow},
Calc. Var. Partial Differential Equations \textbf{65} (2026), Article No. 251.
\href{https://doi.org/10.1007/s00526-026-03417-y}{doi:10.1007/s00526-026-03417-y}.

\bibitem{Jia2020}
H. Jia,
\textit{Linear inviscid damping near monotone shear flows},
SIAM J. Math. Anal. \textbf{52} (2020), no. 1, 623--652.
\href{https://doi.org/10.1137/19M1273232}{doi:10.1137/19M1273232}.

\bibitem{Kagei2011}
Y. Kagei,
\textit{Asymptotic behavior of solutions of the compressible Navier--Stokes equation around the plane Couette flow},
J. Math. Fluid Mech. \textbf{13} (2011), 1--31.

\bibitem{Kagei2012}
Y. Kagei,
\textit{Asymptotic behavior of solutions to the compressible Navier--Stokes equation around a parallel flow},
Arch. Ration. Mech. Anal. \textbf{205} (2012), no. 2, 585--650.

\bibitem{KageiKawashima2006}
Y. Kagei and S. Kawashima,
\textit{Local solvability of an initial boundary value problem for a quasilinear hyperbolic-parabolic system},
J. Hyperbolic Differ. Equ. \textbf{3} (2006), no. 2, 195--232.

\bibitem{KageiTeramoto2020}
Y. Kagei and Y. Teramoto,
\textit{On the spectrum of the linearized operator around compressible Couette flows between two concentric cylinders},
J. Math. Fluid Mech. \textbf{22} (2020), no. 2, Paper No. 21, 23 pp.
\href{https://doi.org/10.1007/s00021-020-0485-7}{doi:10.1007/s00021-020-0485-7}.

\bibitem{KaiserTilgnerVonWahl2005}
R. Kaiser, A. Tilgner, and W. von Wahl,
\textit{A generalized energy functional for plane Couette flow},
SIAM J. Math. Anal. \textbf{37} (2005), no. 2, 438--454.
\href{https://doi.org/10.1137/S0036141004442604}{doi:10.1137/S0036141004442604}.

\bibitem{LiZhang2017}
H.-L. Li and X.-W. Zhang,
\textit{Stability of plane Couette flow for the compressible Navier--Stokes equations with Navier-slip boundary},
J. Differential Equations \textbf{263} (2017), 1160--1187.

\bibitem{LiWangZhang}
M. Li, C. Wang and Z. Zhang,
\textit{Nonlinear stability of 2-D Couette flow for the compressible Navier--Stokes equations at high Reynolds number},
Comm. Math. Phys. \textbf{407} (2026), Article No. 193.
\href{https://doi.org/10.1007/s00220-026-05707-0}{doi:10.1007/s00220-026-05707-0}.

\bibitem{LiWang2025TaylorCouette}
R. Li and Y. Wang,
\textit{Nonlinear stability for compressible Taylor--Couette flow},
Methods Appl. Anal. \textbf{32} (2025), no. 4, 243--270.

\bibitem{Wang2023TaylorCouette}
D. Wang,
\textit{On the global stability of solutions to the compressible Navier--Stokes equation around the Taylor--Couette flow},
Nonlinearity \textbf{36} (2023), no. 1, 1--20.
\href{https://doi.org/10.1088/1361-6544/ac9f9e}{doi:10.1088/1361-6544/ac9f9e}.

\bibitem{WeiZhang2021}
D. Wei and Z. Zhang,
\textit{Transition threshold for the 3D Couette flow in Sobolev space},
Comm. Pure Appl. Math. \textbf{74} (2021), no. 11, 2398--2479.
\href{https://doi.org/10.1002/cpa.21948}{doi:10.1002/cpa.21948}.

\bibitem{WeiZhang2026}
D. Wei and Z. Zhang,
\textit{Asymptotic stability threshold of the 2D Couette flow in a finite channel},
Ann. Inst. H. Poincar\'e Anal. Non Lin\'eaire \textbf{43} (2026), no. 3, 501--540.
\href{https://doi.org/10.4171/AIHPC/177}{doi:10.4171/AIHPC/177}.

\bibitem{ZZZ2022}
L. Zeng, Z. Zhang and R. Zi,
\textit{Linear stability of the Couette flow in the 3D isentropic compressible Navier--Stokes equations},
SIAM J. Math. Anal. \textbf{54} (2022), no. 5, 5698--5741.

\bibitem{ZhangZi2020}
Z. Zhang and R. Zi,
\textit{Convergence to equilibrium for the solution of the full compressible Navier--Stokes equations},
Ann. Inst. H. Poincar\'e Anal. Non Lin\'eaire \textbf{37} (2020), 457--488.
\href{https://doi.org/10.1016/j.anihpc.2019.09.001}{doi:10.1016/j.anihpc.2019.09.001}.

\end{thebibliography}
\endgroup
\end{document}